\documentclass[a4paper,10pt]{article}
\usepackage[dvipsnames]{xcolor}
\usepackage{math}
\usepackage{hyperref}
\usepackage{mathrsfs, mathtools, amsmath}
\usepackage{algorithm}
\usepackage{algpseudocode}

\usepackage[scr=boondox,  
cal=esstix]   
{mathalpha}

\usepackage[utf8]{inputenc}
\usepackage[english]{babel}
\usepackage{todonotes}
\usepackage{biblatex}
\usepackage[indent=20pt]{parskip}

\hypersetup{
	colorlinks=true,
	linkcolor=orange,
	filecolor=magenta,      
	urlcolor=orange,
	citecolor=blue!50
}

\newcommand{\pd}{p^{\dagger}}
\newcommand{\qd}{q^{\dagger}}

\renewcommand{\l}{\ell}

\newcommand{\lp}{\l_{\phi}}

\newcommand{\cP}{\mathcal{P}}
\newcommand{\Sp}{\mathscr{p}}
\newcommand{\Sq}{\mathscr{q}}

\newcommand{\ip}[2]{\left<#1,#2\right>}

\newcommand{\lep}{\left(}
\newcommand{\rep}{\right)}
\newcommand{\email}[1]{\texttt{#1}}

\usepackage{url}
\newtheorem{example}{Example}
\title{A Study of Varying Strengths of Enforcing Correction to Data in Data Assimilation Schemes}
\author{Elizabeth Carlson\thanks{Oregon State University, Corvallis, OR 
		(\email{carleliz@oregonstate.edu}).}
}

\newif\ifshowcomments
\showcommentstrue

\begin{document}
	
	\maketitle

	\begin{abstract}
		Data assimilation (DA) describes a suite of methodologies incorporating data into a dynamical system using a linear feedback control term.  The strength at which that data is assimilated, characterized by a constant $\mu$ in continuous DA (and analogous to covariance inflation for stochastic DA methods), can affect model convergence to the true solution, especially in the presence of noise (which gets amplified by the choice of $\mu$).  In this paper, we minimize $\mu$ in continuous DA for a general dissipative ODE and PDE system with possibly nonlinear but Lipschitz interacting terms, and provide an algorithm to optimally choose such constants.  Second, we investigate continuous DA in when our system of interest has an inertial manifold, a stronger notion of finite dimensional large time behavior than necessary for DA to converge; as an aside, we very mildly improve the lower bound on the spectral gap from \cite{Romanov_1994}. Finally, we define a (to the best of the author's knowledge) time-varying weighted energy function which allows us to consider an even smaller $\mu$ given an ideal (and practical) initial condition at one extreme, and at the other extreme to prove that the limit $\mu \to \infty$ corresponds to the optimal DA algorithm known as direct replacement.  The case of an overly small $\mu$ also leads to a new data assimilation algorithm.
	\end{abstract}
	
	\section{Introduction}
	
	\indent\indent Prediction of physical systems is one of the most significant problems in modern science.  In general, these systems are modeled via differential equations of the form $u^\dagger_t = F(u^\dagger)$.  The umbrella term for incorporating data into these models for the purposes of prediction is called \textit{data assimilation}, proposed originally in the numerical weather prediction community in the 60s and 70s (see, e.g., \cite{KalnayBook}, for a nice outline of the history of data assimilation).   In general, approaches to data assimilation sit in either the stochastic category (with roots beginning essentially with the Kalman filter \cite{Kalman_Bucy_1961}) or deterministic category (the roots beginning with nudging \cite{HokeAnthes1976}).  The fundamental mechanism underlying the majority of these methods lies in the presence of a feedback control term; in particular, we consider the alternative model $u_t = F(u) - \mu(I_h(u)-I_h(u^\dagger))$ \cite{Azouani_Olson_Titi_2014}, where $I_h$ is an interpolation operator and $u^\dagger$ represents the true solution to be recovered.  Here, $\mu$ can be at it's simplest a positive constant, or at its more sophisticated a Kalman gain matrix/operator (depending on whether you are in the ordinary differential equation (ODE) or partial differential equation (PDE) setting, respectively); for a unified description of this setup for both the stochastic and deterministic cases, see Section 3.3 in \cite{Biswas_Branicki_2024}.
	
	The proofs of convergence of these algorithms are very technical and difficult in the case of nonlinear dissipative PDEs, the usual type of the equations of interest in fluid dynamics.  Proofs of well-posedness and convergence Kalman filter variants have been in investigated in the case where $F$ is prescribed as the 2D incompressible Navier-Stokes equations (NSE), one of the prototypical examples of nonlinear dissipative systems for fluid dynamics.  For $I_h$ chosen to be projection onto low Fourier modes, \cite{Bl_mker_2013} proved the convergence of the 3DVAR data assimilation algorithm for the 2D incompressible NSE.  Proofs of the convergence of the deterministic algorithm known as nudging were given in \cite{Azouani_Olson_Titi_2014} for a more general $I_h$ satisfying interpolant bounds from finite element theory.  The theoretical prognostication of a more general interpolant led to this flavor of nudging to be called in the literature either the Azouani-Olson-Titi (AOT) algorithm after the authors or the Continuous Data Assimilation (CDA) algorithm (see any reference of \cite{Azouani_Olson_Titi_2014}; note that CDA here is not to be confused with coupled data assimilation which is also abbreviated CDA in the earth and atmostpheric science literature).  The papers \cite{Biswas_Branicki_2024, SanzAlonso_Waniorek_2025} extended these works to 3DVAR and various flavors of Kalman filter.  Our paper was inspired by two observations.
	\begin{enumerate}
		\item  \textbf{Large $\mu$ amplifies noise on the data}  Convergence proofs require, globally, a sufficiently large $\mu$, which in stochastic data assimilation is known as \textit{covariance inflation}.  In the analytical theory, $\mu$ scales as a large constant comparable with characteristic nondimensional quantities of the system, which for chaotic systems can be quite large.5
		However, a large $\mu$ will amplify any noise in the data coming from the system's solution $u$.  This implies a theoretical understanding of how small $\mu$ can be made is critical for reducing the effect of noise on the quality of the predicted trajectory.
		\item \textbf{Convergence of data assimilation depends on the structure of the underlying dynamics} Convergence proofs also heavily rely on the fact that the systems of equations they are considering have the determining modes/nodes property (see, e.g., \cite{Foias_Manley_Rosa_Temam_2001, FoiasProdi1967, CarlsonFarhatMartinezVictor_2025_part1, CarlsonFarhatMartinezVictor_2025_part2}): colloquially, if eventually the large scales (modes: low Fourier modes; nodes: gridpoints in physical space) of two solutions to the dissipative system converge to one another, then the solutions do as well.  In the two papers \cite{CarlsonFarhatMartinezVictor_2025_part1, CarlsonFarhatMartinezVictor_2025_part2}, it was proven the 2D incompressible NSE (prototypical of parabolic dissipative PDEs) have the property of determining modes \textit{if and only if} nudging converges (though exact equivalence, meaning whether or not the number of determining modes is the same as the number of modes needed for nudging, is not yet proven).  There are now papers showing that for conservative systems such as the Euler equations or Kortweg-De Vries equation, there exist solutions that data assimilation will never be able to recover \cite{Victor_Titi_2025}, though approximations can be made in short time under certain assumptions \cite{Balakrishna_Carlson_Jayanti_2025}.
	\end{enumerate}
	
	In this work, we prove four main theorems using a new proof methodology, inspired greatly by the work of \cite{Romanov_1994}.  First, we minimize $\mu$ for a general dissipative ODE and PDE system with possibly nonlinear but Lipschitz interacting terms, and we provide an algorithm for how to do so for any specific system.  Second, we investigate data assimilation when our system of interest has an inertial manifold, a stronger notion of finite dimensional large time behavior than that of determining modes; as an aside, we very mildly improve the lower bound on the spectral gap from \cite{Romanov_1994}. Thirdly, we consider the case where $\mu$ is smaller than the minimum possible calculated earlier in the manuscript, and show conditions for convergence here and its relation to the choice of initial condition; we also use this to develop a new variation on nudging that is better than traditional nudging (given enough data).  Finally, we use our alternative methodology to extend the work of \cite{CarlsonFarhatMartinezVictor_2025_infinite} to general ODE and PDE systems with Lipschitz right hand side, proving that $\mu \to \infty$ corresponds to the data assimilation algorithm of direct replacement.  All the methods of proof are written to be easily understandable for both an ODE and a PDE audience. We also remark that throughout the paper, our methodology is quite general in that convergence rates are no longer a single fixed value, but there is a window of convergence rates one can choose depending on the dynamics under consideration.

	\section{Preliminaries}    
	\indent\indent We consider the general ODE
	system, 
	\begin{equation}
		\begin{aligned}\label{manifoldSys_template_ODE}
			\frac{d\pd}{dt} 
			&= A_p \pd + g(\pd,\qd)
			\\
			\frac{d\qd}{dt} 
			&= A_q \qd + h(\pd,\qd)
		\end{aligned}
	\end{equation}
	with its nudging data assimilation companion system,
	\begin{equation}
		\begin{aligned}\label{manifoldSys_template_ODE_DA}
			\frac{dp}{dt} 
			&= A_p p + g(p,q) - \mu(p-\pd)
			\\
			\frac{dq}{dt} 
			&= A_q q + h(p,q).
		\end{aligned}
	\end{equation}
	where we assume $g: \mathbb{R}^d \to \mathbb{R}^{d_p}$, $h: \mathbb{R}^d \to \mathbb{R}^{d_q}$ are Lipschitz functions, $d = d_p +d_q$, $d_p, d_q \in \mathbb{N}$.  We also assume that solutions to \eqref{manifoldSys_template_ODE}, \eqref{manifoldSys_template_ODE_DA} exist in $C^1([0,T];\mathbb{R}^d)$ for any $T> 0$.
	We equip $\mathbb{R}^d$ with the usual Euclidean norm $|\cdot|$ and corresponding inner product $\langle \cdot, \cdot \rangle$.  We decompose $\mathbb{R}^d = \mathbb{R}^{d_p} \times \mathbb{R}^{d_q}$, where $\mathbb{R}^{d_p}$ has corresponding norm $\|\cdot\|_p$, and the unobserved subspace $\mathbb{R}^{d_q}$ has corresponding norm $\|\cdot\|_q$.   We will use $|\cdot|$ to denote the Euclidean norm on any finite dimensional space, as well as the induced
	operator norm for matrices acting as linear transformation between any pair of finite dimensional spaces.  We define the full trajectories to be $u^\dagger := \begin{bmatrix} \pd \\ \qd \end{bmatrix}$, $u := \begin{bmatrix} p \\ q\end{bmatrix}$.
	
	We make the following typical assumption.	\begin{assumption}\label{assumptions_PDmatrix}
		For system \eqref{manifoldSys_template_ODE}, suppose that $A = \begin{bmatrix} A_p & \\ & A_q \end{bmatrix}$ is a negative definite matrix such that $\ip{A\xi}{\xi} \leq -\alpha_0|\xi|^2$, $\alpha_0 > 0$, and suppose that $\ip{A_q \xi_q}{\xi_q}_{q} \leq -\alpha_q\|\xi_q\|_{q}^2$ and $\ip{A_p\xi_p}{\xi_p}_{p} \geq -\alpha_p\|\xi_p\|_{p}^2$, with $0 < \alpha_p < \alpha_q$.  Moreover, assume $g,h$ are Lipshitz in both arguments
		\begin{align}
			\|g(p,q) - g(p',q)\|_{p}^2  
			&\leq 
			\l_{p}^2 \|p-p'\|_{p}^2 , \quad
			\|g(p,q)-g(p,q')\|_{p}^2
			\leq
			\l_q^2\|q-q'\|_{q}^2 
			\\
			\|h(p,q) - h(p',q)\|_{q}^2 &\leq
			l_p^2  
			\|p-p'\|_{p}^2,  \quad
			\|h(p,q) - h(p,q')\|_{q}^2 \leq
			l_q^2\|q-q'\|_{q}^2.
		\end{align}
	\end{assumption}
	
	We also look at this in the PDE setting, using the generic setup for parabolic equations in 
	\cite{Romanov_1994}; this is often considered in the slightly more specific setting where $F$ (defined below) is assumed to be bilinear (see, e.g., \cite{Temam_infDim_1997}), but we do not need this assumption for our results.
	Let $H$ be a separable Hilbert space with norm $\|\cdot\|_H$ and inner product $\langle\cdot,\cdot\rangle_H$ (using $\|\cdot\|$ and $\langle\cdot,\cdot\rangle$ when the meaning is clear), and let $-A$ be a self-adjoint, semibounded from below operator with compact resolvent such that $0 < \lambda_n \leq \lambda_{n+1}$ for all $n \in \mathbb{N}$ and $A^\theta$, $\theta \in [0,1)$ is defined to have a dense domain $H_\theta \subset H$.
	
	Let $H = X \times Y$.  We also define the projection operator $\mathscr{P}: H \to X\times \{0\} \subset H$, and $\mathscr{Q} = I - \mathscr{P}$, and thus $\mathscr{Q}: H \to \{0\} \times Y \subset H$.  We consider the PDE
	\begin{equation} \label{dynSys_PDE}
		v^\dagger_t = Av^\dagger + F(v^\dagger),
	\end{equation}
	where $F := G_p+G_q$, with $G_p:H_\theta\to X\times \{0\}$, $G_q: H_\theta \to \{0\}\times Y$, 
	\begin{align}\label{Gp_bound}
		\|G_p(v) - G_p(v')\|_H^2 &\leq L_{pp}^2\|\Sp-\Sp'\|_{H_\theta}^2 + L_{pq}^2\|\Sq-\Sq'\|_{H_\theta}^2
		\\
		\|G_q(v) - G_q(v')\|_H^2 &\leq L_{qp}^2\|\Sp-\Sp'\|_{H_\theta}^2 + L_{qq}^2\|\Sq-\Sq'\|_{H_\theta}^2 \label{Gq_bound}
	\end{align}
	implying 
	\begin{align} \label{F_bound}
		\|F(u) - F(u')\|_H^2 \leq \lep L_{pp}^2+L_{qp}^2\rep\|\Sp-\Sp'\|_{H_\theta}^2 + \lep  L_{pq}^2+L_{qq}^2\rep\|\Sq-\Sq'\|_{H_\theta}^2,
	\end{align} 
	and initial condition $v^\dagger(0) \in H_\theta$.  Given these preliminaries, $v^\dagger(t) \in C([0,T];H) \, \cap \, C^1((0,T];H)$ for some $T> 0$.  We assume that in our setting, we are working with a system such that we can prove there is a unique $v^\dagger(t) \in C([0,T];H_\theta)\,\cap\, C^1((0,T];H)$ for any $T> 0$, i.e. we presume global existence and uniqueness. The data assimilation system is given by
	\begin{equation} \label{dynSys_PDE}
		v_t = Av + F(v) - \mu \mathscr{P}(v-v^\dagger),
	\end{equation}
	again with initial condition $v(0) \in H_\theta$.
	We presume we are also in the case where there exists a solution $v(t) \in C([0,T];H_\theta)\,\cap\, C^1((0,T];H)$ to \eqref{dynSys_PDE} for all $T> 0$.
	
	Now, we rewrite the systems in their components,
	\begin{equation}
		\begin{aligned}\label{manifoldSys_template_PDE}
			\frac{d\Sp^\dagger}{dt} 
			&= A \Sp^\dagger + G_p(\Sp^\dagger+ \Sq^\dagger)
			\\
			\frac{d\Sq^\dagger}{dt} 
			&= A \Sq^\dagger + G_q(\Sp^\dagger+ \Sq^\dagger),
		\end{aligned}
	\end{equation}
	and 
	\begin{equation}
		\begin{aligned}\label{manifoldSys_template_PDE_DA}
			\frac{d\Sp}{dt} 
			&= A \Sp + G_p(\Sp+\Sq) - \mu(\Sp-\Sp^\dagger)
			\\
			\frac{d\Sq}{dt} 
			&= A \Sq + G_q(\Sp+\Sq).
		\end{aligned}
	\end{equation}
	Note that in this case, $\Sp^\dagger, \Sq^\dagger, \Sp, \Sq\in H_\theta$, and therefore $u = \Sp^\dagger + \Sq^\dagger$, $v = \Sp+\Sq$ (analogous to $\begin{bmatrix}p \\0\end{bmatrix}$ and $\begin{bmatrix}0 \\q\end{bmatrix}$ in the ODE case).  For simplicity and ease of comparison to the ODE case, we consider only when $\theta = 0$ (though the extension to $\theta \in (0,1)$ is straightforward).  We now make the following analogous assumption to \ref{assumptions_PDmatrix} for the PDE case.
	\begin{assumption}\label{assumptions_PDmatrix_PDE}
		For system \eqref{manifoldSys_template_PDE}, let $-A$ be a self-adjoint, semibounded from below operator with compact resolvent such that $0 < \lambda_n \leq \lambda_{n+1}$ for all $n \in \mathbb{N}$.  Suppose $\ip{A\xi}{\xi}_H \leq -\alpha_0\|\xi\|_H^2$, $\alpha_0 > 0$, that $\ip{A \Sq}{\Sq} \leq -\alpha_q\|\Sq\|_H^2$ and $\ip{A\Sp}{\Sp}_H \geq -\alpha_p\|\Sp\|_H^2$, with $0 < \alpha_p < \alpha_q$.  We assume \eqref{Gp_bound}, \eqref{Gq_bound}, and therefore \eqref{F_bound} with $\theta = 0$.  Finally, we assume \eqref{manifoldSys_template_PDE} and \eqref{manifoldSys_template_PDE_DA} have unique solutions $v^\dagger \in C([0,T];H) \, \cap \, C^1((0,T]; H)$ and $v \in C([0,T];H) \, \cap \, C^1((0,T]; H)$ for all $T > 0$, respectively.
	\end{assumption}
	
	We briefly note that the ``best" data assimilation system is the $\mu \to \infty$ limit of \eqref{manifoldSys_template_ODE}, known as direct replacement \cite{CarlsonFarhatMartinezVictor_2025_infinite}.  As we send $\mu \to \infty$, in the ODE setting one heuristically expects to converge to the solution of the direct replacement system
	\begin{align*}
		\frac{dq}{dt} = A_q q+h(p^\dagger,q), 
	\end{align*}
	with full solution at any given point in time given by $\begin{bmatrix} p^\dagger \\ q\end{bmatrix}$.  Similarly in the PDE case, one heuristically expects convergence to
	\begin{align*}
		\frac{d\Sq}{dt} = A\Sq + G_q(\Sp^\dagger + \Sq),
	\end{align*}
	with the full solution given by $\Sp^\dagger + \Sq$; this is proven for 2D incompressible NSE in \cite{CarlsonFarhatMartinezVictor_2025_infinite}.
	
	We will also make extensive use of the following observation of orthogonality.
	\begin{lemma}\label{lem:orth}
		Let $\Sp,\Sp' \in \mathscr{P}H$, $\Sq,\Sq' \in \mathscr{Q}H$.  Define $\delta \mathscr{p} = \mathscr{p} - \mathscr{p}'$, $\delta \mathscr{q} = \mathscr{q} - \mathscr{q}'$. Then
		\begin{align*}
			\|\delta \mathscr{p} + \delta \mathscr{q}\| \leq \frac{1}{\sqrt2}(\|\delta \mathscr{p}\| + \|\delta \mathscr{q}\|).
		\end{align*}
	\end{lemma}
	\begin{proof}
		By the fact $\langle \delta \mathscr{p}, \delta \mathscr{q} \rangle =0$,
		\begin{align*}
			\|\delta \mathscr{p} + \delta \mathscr{q}\| &=\lep\|\delta \mathscr{p}\|^2 + \|\delta \mathscr{q}\|^2 \rep^{\frac12}
			\\
			&\leq 2^{\frac12 -1} \lep\lep\|\delta \mathscr{p}\|^2\rep^{\frac12} + \lep \|\delta \mathscr{q}\|^2 \rep^{\frac12}\rep
			\\
			&=
			\frac{1}{\sqrt2}(\|\delta \mathscr{p}\| + \|\delta \mathscr{q}\|).
		\end{align*}
		This is indeed sharp, as equality holds when $\|\delta \Sp\| = \|\delta \Sq\|$.
	\end{proof}

	We will consider the data assimilation equations \eqref{manifoldSys_template_ODE_DA} written in the transformed format
	\begin{equation}
		\begin{aligned}\label{rewritten_DA_IMdata}
			\frac{dP}{dt} &= (A_p-\mu) P + g(\pd+P, q) - g(\pd,\qd)
			\\
			\frac{dq}{dt} &= A_q q + h(\pd+P, q),
		\end{aligned}
	\end{equation}
	where $P = p-p^\dagger$ from \eqref{manifoldSys_template_ODE}, \eqref{manifoldSys_template_ODE_DA}.  
	We also consider the data assimilation equations \eqref{manifoldSys_template_PDE_DA} written in the transformed format
	\begin{equation}
		\begin{aligned}\label{rewritten_DA_IMdata}
			\frac{d\cP}{dt} &= (A-\mu) \cP + G_p(\Sp^\dagger+\cP+\Sq) - G_p(\Sp^\dagger+\Sq^\dagger)
			\\
			\frac{d\Sq}{dt} &= A \Sq + G_q(\Sp^\dagger+\cP+\Sq),
		\end{aligned}
	\end{equation}
	where $\cP = \Sp-\Sp^\dagger$ from \eqref{manifoldSys_template_PDE}, \eqref{manifoldSys_template_PDE_DA}.  Consequently, the true solution in these systems are given by $P = 0, q = q^\dagger$ and $\cP = 0$, $\Sq = \Sq^\dagger$ in the ODE and PDE cases, respectively.
	
	Our key quantity of control for this paper will be the following time-dependent form:
	\begin{align}\label{cone_expWeights_ODE}
		V_{\mu_P, \mu_q}(P,q) :=  e^{-2\mu_q t}|q|^2 + e^{-2\mu_P t}|P|^2,
	\end{align}
	for the ODE case, and 
	\begin{align}
		\mathcal{V}_{\mu_{\cP}, \mu_{\Sq}}(\cP,\Sq) :=  e^{-2\mu_{\Sq} t}|\Sq|^2 + e^{-2\mu_{\cP} t}|\cP|^2. \label{cone_expWeights_PDE}
	\end{align}
	for the PDE case.
	
	\section{Minimal $\mu$ for Synchronization}
	
	\subsection{Minimal $\mu$ and Counterexample}

	\begin{theorem}\label{thm:mu_suff_all_ODE}
		Let Assumption \ref{assumptions_PDmatrix} hold.  Suppose $\alpha_q > l_q$.  Given any initial condition, a solution to \eqref{manifoldSys_template_ODE_DA} will converge exponentially at rate $\gamma$ to the solution of \eqref{manifoldSys_template_ODE} provided that
		\begin{align*}
			\mu + \alpha_0 > \l_p + \gamma + \frac{(\l_q+l_p)^2}{4(\alpha_q - l_q - \gamma)}.
		\end{align*}
	\end{theorem}
	\begin{proof}
		We consider two solutions to the  transformed system of equations \eqref{rewritten_DA_IMdata}, with initial conditions $P(0) = 0, \, q(0) = q^\dagger(0)$, $P'(0) = P_0$, and $q'(0) = q_0$.  Let $\gamma > 0$.  Then, employing  $\langle \cdot, \cdot \rangle$, $|\cdot|$ for both the $\mathbb{R}^{d_p}$ and $\mathbb{R}^{d_q}$ norms/inner product (with the distinction assumed clear from context),
		\begin{align*}
			\frac12 &e^{-2\gamma t}\frac{d}{dt}\lep e^{2\gamma t} V_{(0,0)}(\delta P, \delta q)\rep
			\\
			&= \gamma V_{(0,0)} + \frac12\frac{d}{dt}(|\delta q|^2 + |\delta P|^2)
			\\
			&\leq
			\gamma  V_{(0,0)} - \alpha_q|\delta q|^2 - (\mu + \alpha_0)|\delta P|^2
			\\
			&\qquad 
			+ \langle g(P'+p^\dagger,q') \rangle - g(P+p^\dagger,q),\delta P \rangle
			+ \langle h(P'+p^\dagger,q') \rangle - h(P+p^\dagger,q),\delta q \rangle
			\\
			&\leq
			- \lep\mu + \alpha_0 - \gamma \rep|\delta P|^2 -\lep\alpha_q - \gamma \rep |\delta q|^2
			\\
			&\qquad + \l_p|\delta P|^2 +\l_q|\delta q|| \delta P| + l_p |\delta P|| \delta q| + l_q|\delta q|^2
			\\
			&=  -\lep\mu + \alpha_0 - \l_p - \gamma \rep|\delta P|^2 -\lep\alpha_q - l_q -  \gamma \rep |\delta q|^2 
			\\
			&\qquad + (\l_q+l_q)|\delta P|| \delta q|
		\end{align*}
		The quadratic form can therefore be written
		\begin{align*}
			\begin{bmatrix}
				|\delta q| & |\delta P|
			\end{bmatrix}
			\; Q\;
			\begin{bmatrix}
				|\delta q| \\ |\delta P|
			\end{bmatrix}
			\quad 
			Q :=
			\begin{bmatrix}
				-\lep\alpha_q -l_q- \gamma \rep & \frac{\l_p+l_q}2
				\\
				* & - \lep\mu + \alpha_0 - \l_p - \gamma\rep.
			\end{bmatrix}.
		\end{align*}
		Employing Sylvester's criterion, $Q$ is negative definite if and only if $Q(1,1) < 0$ (true by assumption) and $\det(Q) > 0$:
		\begin{align*}
			\lep\alpha_q -l_q- \gamma \rep \lep\mu + \alpha_0 - \l_p - \gamma \rep &> \frac{(l_p+\l_q)^2}{4},
			\label{detQcondition_muSuffLarge}
		\end{align*}
		which is also true by assumption.
	\end{proof}
	\begin{remark}
		We notice that this lower bound on $\mu$ is sharp.  Indeed, if we choose $g$ and $h$ such that
		\begin{align*}
			\frac{dp^\dagger}{dt} &= -(\alpha_0 - \l_p)p^\dagger + \l_q\qd \\
			\frac{d\qd}{dt} &= -(\alpha_q - l_q)\qd + l_pp,
		\end{align*}
		then all the inequalities in our proof are equalities, and since Sylvester's criterion is an if and only if, the sharpness is established.
	\end{remark}
	
	An analogous proof (see Appendix \ref{proofPDE_minMu}) can be done in the PDE case using $\mathcal{V}_{0,0}$ to obtain the following theorem.

	\begin{theorem}\label{thm:mu_suff_large_all}
		Let Assumption \ref{assumptions_PDmatrix_PDE} hold.  Suppose $\alpha_q > \frac{L_{qq}}{\sqrt2}$.  Given any initial condition, a solution to \eqref{manifoldSys_template_PDE_DA} will converge exponentially at rate $\gamma$ to the solution of \eqref{manifoldSys_template_PDE} provided that
		\begin{align}
			\mu + \alpha_0 > \frac{L_{pp}}{\sqrt2} + \gamma + \frac{(L_{pq}+L_{qp})^2}{8(\alpha_q - \frac{L_{qq}}{\sqrt2} - \gamma)}.
		\end{align}
		If $\frac{L}{\sqrt{2}}= L_{pp} = L_{pq} = L_{qp}= L_{qq}$, then 
		\begin{align}
			\mu + \alpha_0 > \frac{L}{2} + \gamma + \frac{L^2}{4(\alpha_q - L/2 - \gamma)}. \label{ref_to_OG_Romanov_assmp}
		\end{align} 
	\end{theorem}
	The expression \eqref{ref_to_OG_Romanov_assmp} is written to represent the minimal bound necessary given the more commonly written assumption for parabolic PDEs that 
	\begin{align*}
		\|F(u) - F(u')\|_H \leq L\|u- u'\|_{H_\theta},
	\end{align*}
	which per \eqref{F_bound} comes from setting $L_{pp} = L_{pq} = L_{qp}= L_{qq} := \frac{L}{\sqrt{2}}$.
	
	\subsection{Algorithm for Finding Minimal $\mu$ for Large Systems}
	We develop the following algorithm for minimizing $\mu$ in the ODE setting as practical implementation will be most directly carried out in this setting or in a Galerkin ODE truncation of a PDE.  Consequently, we consider the even more general setup where a unique Lipschitz constant is given to each function per variable:
	\begin{equation}
		\begin{aligned}\label{general_system}
			\frac{d}{dt}p_i^\dagger &= -\alpha_ip_i^\dagger + g_i(\vec{p^\dagger}, \vec{q^\dagger})
			\\
			\frac{d}{dt} q_j^\dagger &= -\beta_jq_j^\dagger + h_j(\vec{p^\dagger},\vec{q^\dagger})
		\end{aligned}
	\end{equation}
	with corresponding data assimilation equations in transformed form
	\begin{equation}
		\begin{aligned}\label{general_system_DA}
			\frac{d}{dt}P_i &= -(\alpha_i+\mu_i)P_i + g_i(\vec{P}+\vec{p^\dagger}, \vec{q}) - g_i(\vec{p^\dagger}, \vec{q^\dagger})
			\\
			\frac{d}{dt} q_j &= -\beta_jq_j + h_j(\vec{P}+\vec{p^\dagger},\vec{q}).
		\end{aligned}
	\end{equation}
	Let $g_i$ have Lipschitz constants $\l_p^i,\l_q^i$ and $h_j$ have Lipschitz constants $l_p^j, l_q^j$, analogous to the construction in Assumption \ref{assumptions_PDmatrix}.
	Now, again considering the difference of two solutions $(\vec{P},\vec{q})$ and $(\vec{P'},\vec{q'})$ to \eqref{general_system_DA}, defining $\delta P_i = P_i'- P_i$, $\delta q_i = q'_i-q_i$,
	\begin{align*}
		\frac{d}{dt}\delta P_i 
		&= -(\alpha_i+\mu_i)\delta P_i + g_i(\vec{P'}+\vec{p^\dagger}, \vec{q'}) - g_i(\vec{P}+\vec{p^\dagger}, \vec{q})
		\\
		\frac{d}{dt} \delta q_j &= -\beta_j\delta q_j + h_j(\vec{P'}+\vec{p^\dagger},\vec{q'}) - h_j(\vec{P}+\vec{p^\dagger},\vec{q}).
	\end{align*}
	Then, again using $|\cdot|, \langle\cdot,\cdot\rangle$ to represent the norms/inner products for $\mathbb{R}^{d_p}$ and $\mathbb{R}^{d_q}$ with distinction understood from context,
	\begin{align*}
		\frac12\frac{d}{dt}|\delta P_i|^2 
		&= -(\alpha_i+\mu_i)|\delta P_i|^2  + \langle g_i(\vec{P'}+\vec{p^\dagger}, \vec{q'}) - g_i(\vec{P}+\vec{p^\dagger}, \vec{q}),\delta P_i\rangle
		\\
		&\leq 
		-(\alpha_i+\mu_i)|\delta P_i|^2 + \lep\l_p^i|\delta P| + \l_q^i|\delta q|\rep|\delta P_i|
	\end{align*}
	and
	\begin{align*}
		\frac12\frac{d}{dt}|\delta q_j|^2
		&= -\beta_j|\delta q_j|^2 + \langle h_j(\vec{P'}+\vec{p^\dagger},\vec{q'}) - h_j(\vec{P}+\vec{p^\dagger},\vec{q}), \delta q_j\rangle
		\\
		&\leq 
		-\beta_j|\delta q_j|^2 + \lep l_p^j|\delta P| + l_q^j|\delta q|\rep|\delta q_j|.
	\end{align*}
	Suppose that we have $i \in I, j\in J$, and $|I|, |J| \in \mathbb{N}$.  Then
	\begin{align*}
		\frac12\frac{d}{dt}(|\vec{\delta P}|^2  + |\vec{\delta q}|^2)
		&= \sum\limits_{i\in I, j\in J} \Bigg(-(\alpha_i+\mu_i)|\delta P_i|^2 -\beta_j|\delta q_j|^2 
		\\
		&\qquad + \langle g_i(\vec{P'}+\vec{p^\dagger}, \vec{q'}) - g_i(\vec{P}+\vec{p^\dagger}, \vec{q}),\delta P_i\rangle
		\\
		&\qquad + \langle h_j(\vec{P'}+\vec{p^\dagger},\vec{q'}) - h_j(\vec{P}+\vec{p^\dagger},\vec{q}), \delta q_j\rangle.
		\Bigg)
		\\
		&\leq
		\sum\limits_{i\in I, j\in J} \Bigg(-(\alpha_i+\mu_i)|\delta P_i|^2 -\beta_i|\delta q_i|^2 
		\\
		&\qquad 
		+ \lep \l_p^i\lep\sum\limits_{i'\in I} |\delta P_{i'}|\rep + \l_q^i\lep\sum\limits_{j'\in J} |\delta q_{j'}|\rep\rep|\delta P_i|
		\\
		&\qquad 
		+ \lep l_p^j\lep\sum\limits_{i'\in I} |\delta P_{i'}|\rep + l_q^j\lep\sum\limits_{j'\in J} |\delta q_{j'}|\rep\rep|\delta q_j|
		\Bigg)
	\end{align*}
	This can then be set up in the form $-z^TQz$, with $Q$ symmetric and 
	\begin{align*}
		z = \begin{bmatrix} |\delta P_1| & \cdots & |\delta P_{|I|}| & |\delta q_1| \cdots |\delta q_{|J|}|\end{bmatrix}^T.
	\end{align*}
	An optimization problem can be set up to minimize $\mu$ overall 
	\begin{align*}
		\begin{cases} 
			\text{minimize} \quad \sum\limits_{i\in I} \mu_i^2 \\
			\phantom{blah}\text{ subject to} \quad Q \succ 0
		\end{cases}
	\end{align*}
	
	This will select the smallest possible collection of $\mu_i's$ to nudge the solution in a uniform way.  If a certain observation is less trustworthy than another, a weighted sum of $\mu_i$'s can be minimized instead.  Moreover, if $J = \emptyset$, then the optimization problem will determine which observations are necessary, and at what strength they need to be nudged to.  Most importantly, this is a strictly convex problem and will yield a unique solution.
	
	The author and her student are currently computationally investigating the results of this optimization problem in the context of linear ODEs, nonlinear ODEs, and nonlinear PDEs.
	
	\section{Additional Structure for Smaller $\mu$: Inertial Manifolds \& Initial Conditions}
	
	\subsection{Inertial Manifolds}
	\indent\indent   Consider the system \eqref{manifoldSys_template_PDE} under Assumption \ref{assumptions_PDmatrix_PDE} and suppose $L_{pp} = L_{pq} = L_{qp} = L_{qq}  \equiv L/\sqrt2$.  An inertial manifold for this system is an attracting set that is given by the graph of $(\Sp,\phi(\Sp))$ for some (smoothness properties to be determined) function $\phi$, but necessarily $\Sp$ belongs to a finite-dimensional subspace of your Hilbert space.  Sharp results on the existence of Lipschitz inertial manifolds have been known since the 90s (with trivial modification to the setting of ODEs); specifically, the existence of a Lipschitz inertial manifold holds if and only if $\alpha_q - \alpha_p > 2L$.  The review paper \cite{Zelik_2014} provides a proof of this, collating older works to attain this sharpness result by a change of variables, though two older proofs \cite{Romanov_1994}, \cite{Miklavcic_1991} also provide different proof methods for an almost identical claim.  However, \cite{Zelik_2014, Miklavcic_1991} make no obvious connection between the the spectral gap and the size of the Lipschitz constant of the inertial manifold; thus for our purposes, we reference the work and methods of \cite{Romanov_1994}, which recovers this sharp result in a limiting case and makes a clear connection between the Lipschitz constant and the spectral gap.  
	
	\begin{theorem}[\cite{Romanov_1994}, Theorem 3]\label{thm::Romanov_sharp}
		Consider the system \eqref{manifoldSys_template_PDE} under Assumption \ref{assumptions_PDmatrix_PDE} and suppose $L_{pp} = L_{pq} = L_{qp} = L_{qq}  \equiv L/\sqrt2$.  Let $0 < \l_\phi < 1$, $\omega^{\text{old}}(\l_\phi) := \frac{\l_\phi^2 + \l_\phi^{-2}}2$.  Suppose $\alpha_q > L$, $\alpha_q-\alpha_p > (1+\omega^{\text{old}}(\l_\phi))L$.  Then there exists a unique inertial manifold $H := \{v^\dagger: v^\dagger = \Sp^\dagger + \phi(\Sp^\dagger), \; \Sp^\dagger \in \mathscr{P}H\}$, $\phi$ globally Lipschitz with constant $\l_\phi$, which attracts all trajectories of \eqref{manifoldSys_template_PDE} exponentially fast at rate $\gamma < \alpha_q - L$.  Moreover, all solutions in $H = (\Sp^\dagger,\phi(\Sp^\dagger))$ are such that $\|(\Sp^\dagger,\phi(\Sp^\dagger))\|_H = \mathcal{O}(e^{-\gamma't})$ as $t\to -\infty$ for $\gamma' = \alpha_p + L$, and $\|\phi(\Sp^\dagger)\|_H \leq M $ for all $\Sp^\dagger \in \mathscr{P}H$, some $M >0$.
	\end{theorem}
	
	\begin{remark}
		In the case where $L_{pp}= L_{pq} \neq L_{qp}$ but $L_{qp} = L_{qq}$, the existence of said inertial manifold comes from a trivial modification of the proof of Theorem \ref{thm::Romanov_sharp} in \cite{Romanov_1994}.  The method of proof for the construction of the inertial manifold in Theorem 4 of \cite{Romanov_1994}  requires the assumption that
		$\alpha_q - \alpha_p > 2 (L_{pp}\; \vee \; L_{qq})$; we notice that this is \textit{not} obviously a sharp assumption, as analogous counterexamples for the lack of the existence of an inertial manifold a l{\'a} \cite{Romanov_1994}  would instead require $\alpha_q - \alpha_p > 2  \sqrt{L_{pp}L_{qq}}$; in particular, a nonlinear counterexample would have to be concocted to verify the sharpness of such an assumption.  Hence, for sharpness considerations, we only consider $L_{pp} = L_{pq} = L_{qp} = L_{qq}  \equiv L/\sqrt2$.
	\end{remark}
	
	Throughout the rest of this section, we assume that $\langle\cdot,\cdot\rangle, \, |\cdot|$ represent $\langle\cdot,\cdot\rangle_H, \, \|\cdot\|_H$.  The method of proof for Theorem \ref{thm::Romanov_sharp} rests almost exclusively on the cone \begin{align}
		\mathcal{V}_{\xi}^-(v^\dagger) := |\Sq^\dagger|^2 - \xi^2 |\Sp^\dagger|^2 \label{IM_differenceCone_xi}
	\end{align}
	and proving that, for any two solutions $v^\dagger_1 = \Sp^\dagger_1 + \Sq^\dagger_1, v^\dagger_2 = \Sp^\dagger_2 + \Sq^\dagger_2$, $\delta v^\dagger := v^\dagger_1-v^\dagger_2$,
	\begin{align*}
		\mathcal{V}_{\xi}^-(\delta v^\dagger(t)) &\leq e^{-2\gamma^\dagger t} V_\xi(\delta v^\dagger(0)) 
	\end{align*}
	for some $\gamma^\dagger > 0$ and any $\xi \in (0,1)$.  This is known as the \textit{cone condition}.  This cone expression facilitates the proof of existence of a homeomorphism from $\mathscr{P}H$ to $\mathscr{P}H$ using the trajectories $\Sp$ at any given time.  Once the homeomorphism is established, it is used in conjunction with the cone condition to identify all solutions which are of the dimension of the $\mathscr{P}H$ subspace, defining the inertial manifold.  Moreover, \cite{Romanov_1994} proves that any solution can be bounded by the cone expression, a lemma we restate and reprove here for the edification of the reader.
	\begin{lemma}[\cite{Romanov_1994}]\label{cone_bounds_norm_Romanov}
		Let $0 < \xi < \eta$.  Suppose, for any two elements $\Sp\in \mathscr{P}H, \Sq \in \mathscr{Q}H$, $\mathcal{V}_{\eta}^-(\Sp+\Sq) \geq 0$.  Then
		\begin{align}
			|\Sp+\Sq|^2 \leq \frac{1+\eta^2}{\eta^2 - \xi^2} \mathcal{V}_{\xi}^-(\Sp+\Sq).
		\end{align}
	\end{lemma}
	\begin{proof}
		Suppose $\mathcal{V}_{\eta}^-(\Sp+\Sq) \geq 0$; then trivially $\mathcal{V}_{\xi}^-(\Sp+\Sq) \geq 0$.  In particular, this implies
		\begin{align*}
			|\Sp+\Sq|^2 &= |\Sq|^2 + |\Sp|^2 
			\\
			&\leq (1 +\eta^{-2})|\Sq|^2.
		\end{align*}
		Multiplying both sides by $\eta^2 - \xi^2$, 
		\begin{align*}
			(\eta^2 - \xi^2)|\Sp+\Sq|^2 
			&\leq (\eta^2 - \xi^2)(1 +\eta^{-2})|\Sq|^2
			\\
			&=
			(1+\eta^2)|\Sq|^2 -\xi^2(1+\eta^{-2})|\Sq|^2
			\\
			&\leq
			(1+\eta^2)|\Sq|^2 - \xi^2(1+\eta^{-2})\eta^2|\Sp|^2
			\\
			&=
			(1+\eta^2)(|\Sq|^2 - \xi^2|\Sp|^2),
		\end{align*}
		and the lemma is proved.
	\end{proof}
	
	Consequently, \cite{Romanov_1994}  proves exponential convergence of all solutions to the inertial manifold.  The uniqueness of the inertial manifold follows from the fact that $F$ is globally Lipschitz \cite{Zelik_2014}.
	
	We can in fact slightly improve the results of Theorem \ref{thm::Romanov_sharp} by making the coefficient $\omega^{\text{old}}(\lp)$ smaller (hence the notation); indeed, the size of this coefficient is crucial to ensuring the cone condition holds.  We modify the theorem accordingly.
	
	\begin{theorem}[Modified version of Theorem 4 in \cite{Romanov_1994}]\label{thm:Romanov_new_sharp}
		The assumptions and conclusions of Theorem \ref{thm::Romanov_sharp} hold with $\omega^{\text{old}}(\lp) = \frac{\l_\phi^2 + \l_\phi^{-2}}2$ replaced by the coefficient $\omega(\lp):=\frac{\l_\phi^2 + \l_\phi^{-2}}8 + \frac34 < \omega^{\text{old}}(\lp)$.
	\end{theorem}
	\begin{proof}
		The proof of Romanov is unchanged except for Theorem 4, when proving, for $v^\dagger_1 = \Sp^\dagger_1 + \Sq^\dagger_1$,  $v^\dagger_2 = \Sp^\dagger_2 + \Sq^\dagger_2$, 
		\begin{align*}
			\mathcal{V}_{\xi}^-(v^\dagger_1(t)-v^\dagger_2(t))\leq e^{-2\gamma^\dagger t }\mathcal{V}_{\xi}^-(v^\dagger_1(0)-v^\dagger_2(0)).
		\end{align*}
		This is a decay rate on the cone, which eventually allows Romanov to show that any trajectories that leave this cone must always return to it.  Define $\delta \Sq^\dagger := \Sq^\dagger_1 -\Sq^\dagger_2$, $\delta \Sp^\dagger := \Sp^\dagger_1 - \Sp^\dagger_2$.  Romanov proves this cone condition by determining when $Z:=\frac12 e^{-2\gamma^\dagger t} \frac{d}{dt} \lep e^{2\gamma^\dagger t} \mathcal{V}_{\xi}^- (v_1^\dagger-v_2^\dagger)\rep \leq 0$, obtaining the expression
		\begin{align*}
			Z &= \gamma^\dagger \mathcal{V}_{\xi}^-(v_1^\dagger-v_2^\dagger) + \langle{\dot{\delta \Sq^\dagger}},{\delta \Sq^\dagger}\rangle - \xi^2 \langle{\dot{\delta \Sp^\dagger}},{\delta \Sp^\dagger}\rangle
			\\
			&= \gamma^\dagger |\delta \Sq|^2 - \gamma \xi^2 |\delta \Sp|^2  + \langle{A \delta \Sq^\dagger},{\delta \Sq^\dagger}\rangle  - \langle{A\delta \Sp^\dagger},{\xi^2 \delta \Sp^\dagger}\rangle
			\\
			&\qquad + \langle{G_q(\Sp^\dagger+ \Sq^\dagger) - G_q((\Sp^\dagger)'+(\Sq^\dagger)')},{\delta \Sq^\dagger}\rangle \\
			&\qquad - \langle{G_p(\Sp^\dagger+ \Sq^\dagger) - G
				_p((\Sp^\dagger)'+ (\Sq^\dagger)')},{\xi^2 \delta \Sp^\dagger}\rangle
			\\
			&= \gamma^\dagger |\delta 
			\Sq|^2 - \gamma^\dagger \xi^2 |\delta \Sp|^2  + \langle{A \delta \Sq^\dagger},{\delta \Sq^\dagger}\rangle  - \langle{A \delta \Sp^\dagger},{\xi^2 \delta \Sp^\dagger}\rangle
			\\
			&\qquad + \langle{(G_p+G_q)(\Sp^\dagger+\Sq^\dagger) - (G_p+G_q)((\Sp^\dagger)'+ (\Sq^\dagger)')},{\delta \Sq^\dagger+\xi^2 \delta \Sp^\dagger}\rangle
			\\
			&\leq
			-(\alpha_q - \gamma^\dagger) |\delta \Sq^\dagger|^2 - (\gamma^\dagger-\alpha_p) \xi^2 |\delta \Sp^\dagger|^2 
			\\
			&\qquad + L|\delta \Sp^\dagger + \Sq^\dagger||\delta \Sq^\dagger+\xi^2 \delta \Sp^\dagger|.
		\end{align*}
		At this point, Romanov used the clever trick that, for $a := |\delta \Sq^\dagger|^2, b := |\delta \Sp^\dagger|^2$ and orthogonality, $((a+b)(a+\xi^4 b))^{\frac12} \leq a + \frac{1+\xi^4}2 b$.  This produces the bound
		\begin{align}
			L|\delta \Sp^\dagger + \Sq^\dagger||\delta\Sq^\dagger+\xi^2 \delta \Sp^\dagger| &\leq L \lep |\delta\Sq^\dagger|^2 + \frac{\xi^{-2} + \xi^2}2 \xi^2|\delta \Sp^\dagger|^2\rep.
		\end{align}
		Accordingly, one obtains
		\begin{align}
			Z &\leq
			-(\alpha_q - \gamma^\dagger - L) |\delta \Sq^\dagger|^2 - \lep\gamma^\dagger-\alpha_p-\frac{\xi^{-2} + \xi^2}2L\rep \xi^2 |\delta \Sp^\dagger|^2,
		\end{align}
		yielding decay if and only if $\alpha_q -L > \gamma^\dagger > \alpha_p + \omega^{\text{old}}(\xi)L$; eventually, $\xi$ is identified with the Lipschitz constant of the inertial manifold in a later lemma.
		
		At this point, Romanov used the clever trick that, for $a := |\delta \Sq^\dagger|^2, b := |\delta \Sp^\dagger|^2$ and orthogonality, $((a+b)(a+\xi^4 b))^{\frac12} \leq a + \frac{1+\xi^4}2 b$.  This produces the bound
		\begin{align*}
			L|\delta \Sp^\dagger + \Sq^\dagger||\delta\Sq^\dagger+\xi^2 \delta \Sp^\dagger| &\leq L \lep |\delta\Sq^\dagger|^2 + \frac{\xi^{-2} + \xi^2}2 \xi^2|\delta \Sp^\dagger|^2\rep.
		\end{align*}
		Accordingly, one obtains
		\begin{align*}
			Z &\leq
			-(\alpha_q - \gamma^\dagger - L) |\delta \Sq^\dagger|^2 - \lep\gamma^\dagger-\alpha_p-\frac{\xi^{-2} + \xi^2}2L\rep \xi^2 |\delta \Sp^\dagger|^2,
		\end{align*}
		yielding decay if and only if $\alpha_q -L > \gamma^\dagger > \alpha_p + \omega^{\text{old}}(\xi)L$; eventually, $\xi$ is identified with the Lipschitz constant of the inertial manifold in a later lemma.
		
		We modify this proof to get our improved $\omega(\xi)$.  Using Lemma \ref{lem:orth}, we can write  
		\begin{align*}
			Z&\leq
			-(\alpha_q - \gamma^\dagger) |\delta \Sq^\dagger|^2 - (\gamma^\dagger-\alpha_p) \xi^2 |\delta \Sp^\dagger|^2 
			\\
			&\qquad + \frac{L}{2}\lep|\delta \Sp^\dagger| + |\Sq^\dagger|\rep\lep|\delta \Sq^\dagger|+\xi^2 |\delta \Sp^\dagger|\rep
			\\
			&= -\lep \alpha_q - \gamma^\dagger - \frac{L}2\rep | \delta \Sq^\dagger|^2 - \lep \gamma^\dagger - \alpha_p - \frac{L}2\rep\xi^2|\delta \Sp^\dagger|^2
			\\
			&\qquad + \frac{L}2 (1+\xi^2)|\delta \Sp^\dagger||\delta \Sq|.
		\end{align*}
		This bound can be used to obtain the same result as Romanov, but we instead choose to note that this is the negative of a sum-of-squares polynomial:
		\begin{align}\label{original_IM_SDP_matrix}
			- \lep \begin{bmatrix} |\delta \Sq^\dagger| & |\delta \Sp^\dagger| \end{bmatrix}
			Q
			\begin{bmatrix} |\delta \Sq^\dagger| \\ |\delta \Sp^\dagger| \end{bmatrix} \rep, \; Q: = \begin{bmatrix} 
				(\alpha_q - \gamma^\dagger - \frac{L}2)  & -\frac{L}4(1+\xi^2) \\
				-\frac{L}4(1+\xi^2) & (\gamma^\dagger - \alpha_p - \frac{L}2)\xi^2
			\end{bmatrix}
		\end{align}
		The bound on $Z$ is negative if and only if $Q \succ 0$.  By Sylvester's criterion, the matrix $Q$ is positive definite if and only if the determinant of all leading principal minors are positive.  Indeed, $Q(1,1) > 0$ if $\alpha_q > \gamma^\dagger + \frac{L}2$; here, we take the assumption as in Romanov that $\alpha_q > L$.  Now, suppose that $\gamma^\dagger > \alpha_p + c_pL$ for some $c_p > 0$ to be determined.  Then we can say 
		\begin{align}
			\frac{1}{\xi^2}\text{det}&(Q) =\frac{1}{\xi^2}\lep \lep\alpha_q - \gamma^\dagger - \frac{L}2\rep\lep\gamma^\dagger - \alpha_p - \frac{L}2\rep\xi^2 - \frac{L^2}{16}(1+\xi^2)^2\rep
			\notag 	\\
			&= 
			-(\gamma^\dagger)^2 + \gamma^\dagger(\alpha_q+\alpha_p) - \lep\alpha_q-\frac{L}2\rep\lep\alpha_p+\frac{L}2\rep - \frac{L^2}{16}\frac{(1+\xi^2)^2}{\xi^2} 
			\notag \\
			&=
			-\lep\gamma^\dagger - \frac{\alpha_p+\alpha_q}2\rep^2 + \frac{(\alpha_p+\alpha_q)^2}{4} - \lep\alpha_q - \frac{L}2\rep\lep\alpha_p+\frac{L}2\rep  - \frac{L^2}{16}\frac{(1+\xi^2)^2}{\xi^2}. \label{latest_Qbound_alternateRomanov_thm}
		\end{align}
		Necessarily, $\alpha_q - c_qL > \gamma^\dagger > \alpha_p + c_pL$ for some $c_p, c_q \geq \frac12$.   This is equivalent to the inequality
		\begin{align}
			\frac{\alpha_q-\alpha_p}2 - c_qL > \gamma^\dagger - \frac{\alpha_q+\alpha_p}2 > -\frac{\alpha_q - \alpha_p}2 + c_pL. \label{key_inequality_on_gamma_IM}
		\end{align}
		Suppose that $\gamma^\dagger - \frac{\alpha_q+\alpha_p}2 > 0$.  Rearranging \eqref{latest_Qbound_alternateRomanov_thm} and using the upper bound from \eqref{key_inequality_on_gamma_IM}, one finds that in order to preserve positivity of $\det{Q}$
		\begin{align*}
			\frac{(\alpha_p+\alpha_q)^2}{4} - \lep\alpha_q - \frac{L}2\rep\lep\alpha_p+\frac{L}2\rep
			&> \lep\frac{\alpha_q-\alpha_p}2 - c_qL\rep^2 + \frac{L^2}{16}\frac{(1+\xi^2)^2}{\xi^2}
			\\
			\frac{\alpha_p^2+\alpha_q^2}{4} - \frac12 \alpha_p\alpha_q - (\alpha_q-\alpha_p)\frac{L}2 + \frac{L^2}4 
			&> \frac{\alpha_p^2+\alpha_q^2}4 - \frac12\alpha_p\alpha_q - (\alpha_q-\alpha_p)c_qL 
			\\&\qquad +c_q^2L^2 + \frac{L^2}{16}\frac{(1+\xi^2)^2}{\xi^2}
			\\
			\lep c_q - \frac12 \rep(\alpha_q-\alpha_p) L  &> \lep c_q^2-\frac18\rep L^2 + \frac{L^2}{16}(\xi^{-2}+\xi^2)
			\\
			(\alpha_q-\alpha_p)   &> \lep\frac{c_q^2-\frac18}{\lep c_q - \frac12 \rep}  + \frac{1}{16\lep c_q - \frac12 \rep}(\xi^{-2}+\xi^2)\rep L.
		\end{align*}
		Since we have presumed in this case that $\gamma^\dagger -\frac{\alpha_q+ \alpha_p}2 >0,$ this implies that $\alpha_q - \alpha_p > 2c_qL$.  It can be shown that $c_q = 1$ minimizes this expression (as the minimum of $x^{-2}+x^2$ is 2 at $x =1$, and then this requires finding the minimum of 
		\begin{align*}
			\lep\frac{c_q^2-\frac18}{\lep c_q - \frac12 \rep}  + \frac{1}{16\lep c_q - \frac12 \rep}2\rep = \frac{c_q^2}{c_q-1/2}, 
		\end{align*}
		which is minimized at $c_q =1$ since we presumed $c_q > 1/2$), and thus, 
		\begin{align*}
			(\alpha_q-\alpha_p)   &> \lep\frac74  + \frac{1}{8}(\xi^{-2}+\xi^2)\rep L.
		\end{align*}
		Consequently, $c_p = \omega(\xi)$, as stated in the hypothesis.  
		Now presume instead that $\gamma^\dagger >0 $ and that $\gamma^\dagger - \frac{\alpha_q+\alpha_p}2 < 0$.  Then, \eqref{key_inequality_on_gamma_IM}
		becomes 
		\begin{align*}
			c_qL - \frac{\alpha_q-\alpha_p}2 < -\lep \gamma^\dagger - \frac{\alpha_q+\alpha_p}2\rep < \frac{\alpha_q - \alpha_p}2 - c_pL.
		\end{align*}
		Therefore, we can follow an identical procedure as above to obtain 
		\begin{align*}
			(\alpha_q-\alpha_p) 
			&> \lep\frac{\lep c_p^2-\frac18\rep}{ \lep c_p-\frac12\rep}  + \frac{1}{16 \lep c_p-\frac12\rep}(\xi^{-2}+\xi^2)\rep L.
		\end{align*}
		This again implies the $c_p=1$ minimizes this expression; if this violates \eqref{key_inequality_on_gamma_IM}, then we make $\gamma^\dagger$ larger so that we are in the previous case.   Thus, 
		\begin{align}
			(\alpha_q-\alpha_p) 
			&> \frac{\lep1-\frac18\rep}{ \lep 1-\frac12\rep} L + \frac{L}{8}(\xi^{-2}+\xi^2)\notag
			\\
			&= \lep \frac74 + \frac{1}8(\xi^{-2}+\xi^2)\rep L. \label{most_useful_expression}
		\end{align}
		In this case, $c_q = \omega(\xi)L$.  Again, since $\xi$ is later identified with the Lipschitz constant $\lp$, the conclusion holds.
	\end{proof}
	\begin{remark}
		This modification of the proof of Theorem \ref{thm:Romanov_new_sharp} follows similarly when $\theta > 0$.
	\end{remark}
	
	By definition, trajectories on the inertial manifold are perfectly determined by the ODE
	\begin{align}\label{IM_equation_finiteDim}
		\frac{d\Sp^\dagger}{dt} &= A_p\Sp^\dagger+ g(\Sp^\dagger, \phi(\Sp^\dagger)),
	\end{align}
	where $\phi$ again is the function describing the inertial manifold.
	Using this form, we construct the following example to show convergence of nudging in the knowledge of and receiving data from an inertial manifold with a $\mu$ \textit{smaller} than that prognosticated by Theorems \ref{thm:mu_suff_all_ODE} and \ref{thm:mu_suff_large_all}.
	\begin{example}
		Consider the system
		\begin{align*}
			\dot{x} &= -\frac1{10} x + g_1(x,y,z) \\
			\dot{y} &= -\frac18 y + g_2(x,y,,z) \\
			\dot{z} &= -\alpha_q z + h(x,y,z)
		\end{align*}
		where we assume the Lipschitz constants of $g_1,g_2$, and $h$ are all $2$.
		Let $\alpha_q = \frac18 + 2(\omega(h)+1) + \frac1{10}$.  Note that this system satisfies the hypotheses of Theorem \ref{thm::Romanov_sharp} with $h = \frac45$, implying $\alpha_q = 4.275625$, and we write the inertial manifold as $z = \phi(x,y)$.  Let us define
		\begin{align*}
			\dot{\tilde{x}} &= -\frac1{10}\tilde{x} + g_1(\tilde{x}, \tilde{y}, \phi(\tilde{x}, \tilde{y})) - \mu(\tilde{x}-x)
			\\
			\dot{\tilde{y}} &= -\frac18 \tilde{y} + g_2(\tilde{x}, \tilde{y}, \phi(\tilde{x}, \tilde{y})) - \mu(\tilde{y}-y),
		\end{align*}
		with the difference system given by, with $\delta x = \tilde{x}-x$, $\delta y = \tilde{y}-y$, $\delta z = \tilde{z} - \phi(x,y)$,
		\begin{align*}
			\dot{\delta x} &= \lep-\frac1{10} - \mu\rep\delta x + g_1(\tilde{x}, \tilde{y}, \phi(\tilde{x}, \tilde{y})) - g_1(x,y,\phi(x,y))
			\\
			\dot{\delta y} &= \lep-\frac18-\mu\rep \delta y + g_2(\tilde{x}, \tilde{y}, \phi(\tilde{x}, \tilde{y})) - g_2(x,y,\phi(x,y)).
		\end{align*}
		Then,
		\begin{align*}
			\frac12 \frac{d}{dt} \lep |\delta x|^2 + |\delta y|^2\rep &\leq \lep-\frac1{10} - \mu\rep |\delta x|^2 + \lep-\frac18-\mu\rep|\delta y|^2 
			\\
			&\qquad + 2\lep |\delta x| + |\delta y| + |\phi(\tilde{x}, \tilde{y}) - \phi(x,y)|\rep(|\delta x|+|\delta y|)
			\\
			&\leq \lep-\frac1{10} - \mu\rep\lep |\delta x|^2 + |\delta y|^2\rep
			\\
			&\qquad + 2\lep 1 + h\rep(|\delta x|+|\delta y|)^2,
		\end{align*}
		which implies decay for $\mu > 2(1+h)- \frac1{10} = \frac{35}{10} = 3.5$, but this is strictly less than the minimum value of $\frac{4}{4.275625-2}-\frac1{10} + 2 \approx 3.66$ given by nudging.
	\end{example}
	
	This brief example shows that a version of the nudged system will synchronize to solution of \eqref{IM_equation_finiteDim} with a \textit{smaller} $\mu$ if data is being received from a known inertial manifold for \eqref{IM_equation_finiteDim}.
	Without this assumption, a corollary of Theorem \ref{thm:mu_suff_large_all} (though weaker than the theorem itself) holds.
	\begin{corollary}
		Let the assumptions of Theorems \ref{thm:mu_suff_large_all}, \ref{thm:Romanov_new_sharp} hold.  It is also true that, writing $\gamma = \epsilon L$, $\epsilon > 0$, and 
		\begin{align*}
			\mu + \alpha_0 > L\lep\frac{1}{2} + \epsilon + \frac{1}{4( 1/2+ \alpha_p/L+\omega(\lp))}\rep
		\end{align*}
		every solution of \eqref{manifoldSys_template_PDE_DA} converges to the corresponding solution of \eqref{manifoldSys_template_PDE}.  Therefore, \eqref{manifoldSys_template_PDE_DA} has the inertial manifold given by a single trajectory $(\Sp^\dagger,\phi(\Sp^\dagger)).$
	\end{corollary}
	\begin{proof}
		This follows directly from the assumption that $\alpha_q - L > \gamma^\dagger > \alpha_p +\omega(\lp)L$ for some $\gamma^\dagger > 0$.  Here, we choose $\gamma = \gamma^\dagger$.
	\end{proof}
	
	In the case where if there exists no nudging or we nudge extremely weakly, an inertial manifold exists for \eqref{manifoldSys_template_ODE_DA} so long as the conditions of Theorem 2.1 in \cite{Carvalho_etal_2025} are satisfied; this treats the model as a non-autonomous system.  However, this requires the tightest spectral gap to be at least $\alpha_q - (\alpha_p+\mu) > (3+\sqrt2)L$, which here is nowhere near the tightest spectral gap for the stationary case.
	Consequently, we prove the error in the high modes is bounded by the error in the low modes (a trivial conclusion) for the traditional spectral gap of $\alpha_q - (\alpha_p+\mu) > (1+\omega(\lp))L$.  Indeed, these results follow almost immediately from the work of \cite{Romanov_1994}, but we prove it here for completeness.
	
	\begin{theorem}\label{smallMu_IM_bounds}
		Let $\text{gr}\{(\Sp^\dagger,\phi(\Sp^\dagger)): \Sp^\dagger \in \mathscr{P}H\}$ be an inertial manifold for \eqref{manifoldSys_template_ODE}, where $\phi$ has a Lipschitz constant $\lp < 1$, $\alpha_q -L > \alpha_p + \omega(\lp)L$.  Let $\xi \in [\lp,1]$.  Let $1 \gg\mu \geq 0$ such that $\alpha_q -L > \alpha_p + \omega(\lp)L+\mu$. Let $\Sq_0 = \phi(\Sp^\dagger(0))$, $\cP_0 = 0$ proscribe the solution $\cP + \Sq$ to \eqref{rewritten_DA_IMdata} (which is exactly realized by the true solution $v^\dagger$), and any other solution $\cP' + \Sq'$ to \eqref{rewritten_DA_IMdata} with initial condition $\cP_0'+\Sq_0'$.  Let $\delta \cP = \cP'-\cP$, $\delta \Sq = \Sq'-\Sq$.
		\begin{enumerate}
			\item If $|\delta \Sq_0|^2 - \xi^2 |\delta \cP_0|^2 \leq 0$, then
			\begin{align*}
				|\delta \Sq(t)|^2 \leq \xi^2 |\delta \cP(t)|^2 \; \forall \; t\geq 0.
			\end{align*}
			\item If $|\delta \Sq_0|^2 - \xi^2 |\delta \cP_0|^2\geq 0$, then
			\begin{align*}
				|\delta \Sq(t)|^2 + |\delta \cP(t)|^2 \\left  e^{-2\beta t}(|\delta \Sq_0|^2 - \xi^2 |\delta \cP_0|^2) \; \forall \; t\in [0,t^*]
			\end{align*}
			for some $t^* > 0$ and $ \xi \in [\lp,1]$, $\alpha_p + \omega(\lp)L + \mu < \beta < \alpha_q-L$.
		\end{enumerate}
	\end{theorem}
	\begin{proof}
		Let $\beta > 0$.  For ease of notation, define $DG_p := G_p(\Sp^\dagger + \cP', \Sq') - G_p(\Sp^\dagger + \cP, \Sq), DG_q := G_q(\Sp^\dagger + \cP', \Sq') - G_q(\Sp^\dagger + \cP, \Sq)$.  Then, 
		\begin{align*}
			\frac{d}{dt}\delta \cP &= (A_p-\mu) \delta \cP + DG_p
			\\
			\frac{d}{dt}\delta \Sq &= A_q \delta \Sq + DG_q.
		\end{align*} 
		Then, consider $\mathcal{V}^-_\xi(\delta \cP + \delta \Sq)$, and 
		\begin{align*}
			\frac12 e^{-2\beta t} &\frac{d}{dt}\lep e^{2\beta t} (|\delta \Sq|^2 - \xi^2 |\delta \cP|^2)\rep
			\\
			&\leq 
			\beta V_\xi -\alpha_q|\delta q|^2 +(\alpha_p+\mu)\xi^2 |\cP|^2 + L|\delta \cP + \delta \Sq||\delta \Sq -\xi^2 \delta \cP|
			\\
			&\leq 
			\beta V_\xi -\alpha_q|\delta \Sq|^2 +(\alpha_p+\mu)\xi^2 |\cP|^2 + \frac{L}2(|\delta \cP| + |\delta \Sq|)(|\delta \Sq|+\xi^2 |\delta \cP|)
			\\
			&=
			-\lep\alpha_q - \beta - \frac{L}2\rep|\delta \Sq|^2 - \lep\beta - \alpha_p - \mu- \frac{L}2\rep|\delta \cP|^2 
			\\
			&\qquad + \frac{L}2 (1+\xi^2)|\delta \cP||\delta \Sq|.
		\end{align*}
		Again, we can write this as a sum-of-squares polynomial
		\begin{align*}
			\begin{bmatrix}
				|\delta \Sq| & |\delta \cP|
			\end{bmatrix}
			\;Q\;
			\begin{bmatrix}
				|\delta \Sq| \\ |\delta \cP|
			\end{bmatrix}, \quad 
			Q:= 
			\begin{bmatrix}
				-\lep\alpha_q - \beta - \frac{L}2\rep & \frac{L}4(1+\xi^2)
				\\
				*& - \lep\beta - \alpha_p-\mu - \frac{L}2\rep\xi^2.
			\end{bmatrix}
		\end{align*}
		We note this is the exact same matrix form we obtained in \eqref{original_IM_SDP_matrix}.  So, we simply need to prove, again via Sylvester's criterion,
		\begin{align}\label{detQ_mu_is_0}
			\text{det}(Q) &= \lep\alpha_q-\beta-\frac{L}2\rep\lep\beta - \alpha_p -\mu- \frac{L}2\rep\xi^2 - \frac{L^2}{16}(1+\xi^2)^2 > 0.
		\end{align}
		Scaling by $\xi^{-2}$ and expanding the determinant in $\beta$ yields the quadratic form
		\begin{align*}
			-\beta^2 + (\alpha_q + (\alpha_p+\mu))\beta - (\alpha_p+\mu)\alpha_q - \frac{L}2(\alpha_q-(\alpha_p+\mu)) +\frac{L^2}4 - \frac{L^2}{16}(\xi^{-2}+2+\xi^2)
		\end{align*}
		which is maximized at $\beta_* = (\alpha_q + (\alpha_p+\mu))/2$.  Substituting this into \eqref{detQ_mu_is_0}, we wish to show
		\begin{align*}
			&\lep\alpha_q-\beta_*-\frac{L}2\rep\lep\beta_* - \alpha_p - \frac{L}2\rep\xi^2
			\\
			&= \lep\alpha_q-\lep \frac{\alpha_q + (\alpha_p+\mu)}2\rep-\frac{L}2\rep\lep\lep \frac{\alpha_q + (\alpha_p+\mu)}2\rep -(\alpha_p+\mu) - \frac{L}2\rep\xi^2
			\\
			&= \lep \frac{\alpha_q - (\alpha_p+\mu)}2-\frac{L}2\rep\lep \frac{\alpha_q - (\alpha_p+\mu)}2- \frac{L}2\rep\xi^2 \stackrel{?}{>} \frac{L^2}{16}(1+\xi^2)^2 .
		\end{align*}
		From here, we take the left hand side (LHS) of the above equation and show instead the following:
		\begin{align*}
			\text{(LHS)} >
			\lep \frac{(1+\omega(\lp))L}2-\frac{L}2\rep\lep \frac{(1+\omega(\lp))L}2- \frac{L}2\rep\xi^2 &\stackrel{?}{>} \frac{L^2}{16}(1+\xi^2)^2
			\\
			\lep \frac{\omega(\lp)L}2\rep^2\xi^2 &\stackrel{?}{>} \frac{L^2}{16}(1+\xi^2)^2
			\\
			\lep \frac{\omega(\lp)L}2\rep\xi &\stackrel{?}{>} \frac{L}{4}(1+\xi^2)
			\\
			\frac38 L + \frac{\lp^{-2}+\lp^2}{16}L
			&\stackrel{?}{>} \frac{L}{4}(\xi^{-1}+\xi).
		\end{align*}
		This last inequality holds if $1\geq \xi \geq \lp$.  Therefore, we have that
		\begin{align*}
			|\delta \Sq|^2 - \xi^2|\delta \cP|^2 &\leq e^{-(\alpha_q+\alpha_p)t}\lep |\delta \Sq(0)|^2 - \xi^2 |\delta \cP(0)|^2\rep .
		\end{align*}
		This implies that, if we begin with $|\delta \Sq(0)|^2 \leq \xi^2|\delta \cP(0)|^2$, then $|\delta \Sq(t)|^2 \leq \xi^2|\delta \cP(t)|^2$ for all $t \geq 0$.  Otherwise, if $|\delta \Sq(0)|^2 > \xi^2|\delta \cP(0)|^2$, then by continuity in time there exists a $t^*$ such that $|\delta \Sq(t)|^2 > \xi^2|\delta \cP(t)|^2$ for $t \in [0,t^*)$.  By Lemma \ref{cone_bounds_norm_Romanov}, we then have for $t \in [0,t^*)$
		\begin{align*}
			|\delta P(t) + \delta q(t)|^2 \lesssim |\delta q(t)|^2 - \xi^2 |\delta P(t)|^2 \lesssim e^{-2\beta t}(|\delta q_0|^2 - \xi^2|\delta P_0|^2),
		\end{align*}
		which implies that at least for short time, there is a global bound over the error.
	\end{proof}
	
	While a weak theorem in general, attempts to obtain convergence for $\mu < \mu_{\text{crit}}$ led to the results in the next section.
	
	\subsection{Smaller $\mu$ Given ``Best" Initial Condition} \label{bestIC_smallestMu}
	
	\indent\indent  In this section, we address what happens in the case where we still have negative dominant behavior but cannot guarantee the convergence of the entire system.  Notably, consider the following example.
	\begin{example}
		If we have the system of equations (with $a,b,c,d > 0$)
		\begin{align*}
			\dot{\delta P} &= -a\delta P + b\delta q \\
			\dot{\delta q} &= c\delta P-d\delta q
		\end{align*}
		the eigenvalues are
		\begin{align*}
			\lambda_1 &= \frac{- (a+d) - \sqrt{(a-d)^2 + 4bc}}2 \\
			\lambda_2 &= \frac{- (a+d) + \sqrt{(a-d)^2 + 4bc}}2.
		\end{align*}
		If both eigenvalues do not have negative real part, we have instead a saddle point for the origin.  This implies that a smaller $\mu$ will allow convergence along the stable direction, which in this case will be the eigenvector corresponding to $\lambda_1$.  This implies, since we wish to recover the true solution $P = 0$ and $q = q^\dagger,$ then $[\delta P, \delta q]$ has to be initialized along the stable direction, which requires exact knowledge of $q^\dagger$ at some point in time.
	\end{example} 
	
	In more complex systems, the evolution terms may only satisfy the dominating Lipschitz constants for limited amounts of time.  For the following theorem, we consider the PDE setting where $L_{pp} = L_{pq} = L_{qp} = L_{qq}= L/\sqrt2$ for interpretability.  (Though again, the proof is written so as to be analogous to the ODE setup.)
	
	\begin{theorem}\label{control_smallest_mu_neg}
		Let Assumption \ref{assumptions_PDmatrix_PDE} hold.  Suppose $\alpha_0 + \mu > \frac{L}{2}$, and 
		\begin{align}\label{aq_lessThanCritical}
			\alpha_q - \frac{L}2 - \frac{L}{4(\mu+\alpha_0)/L-2} &> \gamma > 0.
		\end{align}
		Let $v^\dagger = \Sp^\dagger +\Sq^\dagger$ be a solution to \eqref{manifoldSys_template_PDE} with $F$ having Lipschitz constant $L$.  Consider two solutions to \eqref{rewritten_DA_IMdata} with $\cP(0) = 0$, $\Sq(0) = \Sq^\dagger_0$, $\cP'(0) = 0$, $\Sq'(0) = \Sq_0$ arbitrary.  Then three possibilities exist:
		\begin{itemize}
			\item $|\delta \cP| \to 0$ and $|\delta \Sq| \to 0$ exponentially in time,
			\item $|\delta \cP| \to c_1$ and $|\delta \Sq| \to c_2$ exponentially in time for some $c_1, c_2 \geq 0$, or
			\item there exists a $t^*> 0$ such that $|\delta \Sq(t)| \leq e^{-\gamma \min\{t,t^*\}}|\delta \Sq_0|$ and $|\delta \cP(t)| \leq \frac{L}{2(\mu+\alpha_0-L/2)}e^{-\gamma \min\{t,t^*\}}|\delta \Sq_0|$ and  for all $t > 0$.
		\end{itemize}
	\end{theorem}
	
	\begin{remark}
		Take $\mu + \alpha_0 = L$.  Then the condition \eqref{aq_lessThanCritical} is simply $\alpha_q- L > 0$, which, while required for the existence of an inertial manifold, is weaker than the assumption that $\alpha_q - \alpha_p > 2L$.  Notably, $\mu$ is significantly smaller than that required in Theorem \ref{thm:mu_suff_large_all}.
	\end{remark}
	
	\begin{remark}
		This theorem illustrates what is colloquially observed in the community's numerical simulations, where exponential decay of the error is observed and then the error remains bounded afterwards but always below the initial error.
	\end{remark}
	
	\begin{proof}
		We observe that 
		\begin{align}
			\frac12\frac{d}{dt}|\delta \cP|^2 
			&\leq -(\mu+\alpha_0)|\delta \cP|^2 + L|\delta \cP + \delta \Sq| |\delta \cP|
			\\
			\frac{d}{dt}|\delta \cP| 
			&\leq -(\mu+\alpha_0)|\delta \cP| + L|\delta \cP + \delta \Sq|
			\\
			&\leq -\lep\mu+\alpha_0-\frac{L}2\rep|\delta \cP| + \frac{L}2|\delta \Sq|;
		\end{align}
		therefore, if $\frac{d}{dt}|\delta \cP| \geq 0$, 
		\begin{align}
			0\leq \frac{d}{dt}|\delta \cP| 
			&\leq -\lep\mu+\alpha_0-\frac{L}2\rep|\delta \cP|+ \frac{L}2| \delta \Sq|
			\\
			\lep\mu+\alpha_0-\frac{L}2\rep|\delta \cP| &\leq   \frac{L}2| \delta \Sq|.  \label{deltaP_UB}
		\end{align}
		By our choice of initial conditions, we have $\delta \cP(0) = 0$.  Thus, by continuity, $\frac{d}{dt}|\delta \cP|\geq 0$ over some time interval $[0,t^*)$.
		Define $\mu+\alpha_0 =: c_\mu L$.
		Let us consider $\mathcal{V}_{(\mu_P,0)}$, and let $\gamma > 0$.  Then
		\begin{align*}
			\frac12 &e^{-2\gamma t}\frac{d}{dt} \lep e^{2 \gamma t} \mathcal{V}_{(\mu_P,0)} \rep
			\\
			&\leq
			-\lep\alpha_q - \gamma - \frac{L}2\rep |\delta \Sq|^2 - \lep\mu + \alpha_0 + \mu_P- \gamma - \frac{L}2\rep e^{-2\mu_P t}|\delta \cP|^2
			\\
			&\qquad + \frac{L}2 |\delta \cP||\delta \Sq| + \frac{L}2e^{-2\mu_P t}|\delta \cP||\delta \Sq|
			\\
			&\leq
			-\lep\alpha_q - \gamma - \frac{L}2\rep |\delta \Sq|^2 - \lep\mu + \alpha_0 + \mu_P- \gamma - \frac{L}2\rep e^{-2\mu_P t}|\delta \cP|^2
			\\
			&\qquad + \frac{L}2 \lep \frac{L}{(2c_\mu - 1)L}\rep |\delta \Sq|^2 + \frac{L}2e^{-2\mu_P t}|\delta \cP||\delta \Sq|
			\\
			&=
			-\lep \alpha_q - \gamma - \frac{L}2 - \frac{L}{4 c_\mu - 2}\rep |\delta \Sq|^2 - \lep\mu + \alpha_0 + \mu_P- \gamma - \frac{L}2\rep e^{-2\mu_P t}|\delta \cP|^2
			\\
			&\qquad + \frac{L}2e^{-2\mu_P t}|\delta \cP||\delta \Sq|
			\\
			&\leq 
			-\lep \alpha_q - \gamma - \frac{L}2 - \frac{L}{4 c_\mu - 2}\rep |\delta \Sq|^2 - \lep\mu + \alpha_0 + \mu_P- \gamma - \frac{L}2\rep e^{-4\mu_P t}|\delta \cP|^2
			\\
			&\qquad + \frac{L}2e^{-2\mu_P t}|\delta \cP||\delta \Sq|
		\end{align*}
		Again, we have that, $z = \begin{bmatrix}
			|\delta \Sq| & e^{-2 \mu_P t}|\delta \cP|
		\end{bmatrix}^T$
		\begin{align*}
			z^T Q z, \quad 
			Q:= \begin{bmatrix}
				-\lep \alpha_q - \gamma - \frac{L}2 - \frac{L}{4 c_\mu - 2}\rep & \frac{L}4 
				\\
				* & - \lep\mu + \alpha_0 + \mu_P- \gamma - \frac{L}2\rep
			\end{bmatrix}
		\end{align*}
		By assumption $Q(1,1) < 0$.  Then, again computing $\det(Q)$,
		\begin{align*}
			\lep \alpha_q - \gamma - \frac{L}2 - \frac{L}{4c_\mu - 2}\rep \lep\mu + \alpha_0 + \mu_P- \gamma - \frac{L}2\rep - \frac{L^2}{16},
		\end{align*}
		which is positive if we choose $\mu_P$ sufficiently large.  Thus, for sufficiently large $\mu_P$, we indeed have that 
		\begin{align*}
			|\delta q(t)|^2 + e^{-2\mu_P t}|\delta \cP(t)|^2 \leq e^{-2\gamma (t-\tau)} (|\delta \Sq(\tau)|^2 + e^{-2\mu_P \tau}|\delta \cP(\tau)|^2)
		\end{align*}
		for all $0\leq \tau < t \leq t^*$.
		Indeed, taking the limit as $\mu_P \to \infty$, which we can do for any fixed time $t$, we have that
		\begin{align*}
			|\delta \Sq(t)|^2 \leq e^{-2\gamma (t-\tau)} |\delta \Sq(\tau)|^2,
		\end{align*}
		which implies that decay of $|\delta \Sq|$ over the time window $[0,t_1]$ is solely dependent on the past information of $|\delta \Sq|$, and \textit{not} $|\delta \cP|$.  This does, however, imply that $|\delta \cP|$ is also bounded above by a monotonically decreasing quantity.  If $t^*$ is not finite, then directly we have that $|\delta \cP| \to 0$ and $|\delta \Sq| \to 0$ as $t\to \infty$.  Else if $t_1 < \infty$, we then switch to the case where
		\begin{align*}
			\lep\mu+\alpha_0-\frac{L}{2}\rep|\delta \cP| &>   \frac{L}{2}| \delta \Sq|,  \label{deltaP_LB}
		\end{align*}
		which immediately implies $\frac{d}{dt} |\delta \cP| < 0$.  If this inequality holds for all $t > t_1$, then $|\delta \cP| \to c_1$ and $|\delta \Sq|\to c_2$ for some constants $c_1, c_2 \geq 0$.  Otherwise, there exists $t_2< \infty$ such that for all $ t\in [t_1, t_2)$,
		\begin{align*}
			|\delta \cP(t)| &< |\delta \cP(t_1)| \leq \frac{L}{\sqrt2(\mu+\alpha_0 - L/\sqrt2)} e^{-\gamma t_1} |\delta \Sq_0| \\
			|\delta \Sq(t)| &\leq e^{-\gamma t_1}|\delta \Sq_0|.
		\end{align*}
		For illustrative purposes, we compute one more iteration.  If $t_2< \infty$, there exists $t_3 > t_2$ also finite such that, for $t \in [t_2,t_3]$,
		\begin{align*}
			|\delta \Sq (t)| \leq e^{-\gamma(t-t_2)} |\delta \Sq(t_2)| \leq e^{-\gamma(\min\{t,t_3\} - t_2 + t_1)} |\delta \Sq_0|,
		\end{align*}
		and thus, 
		\begin{align*}
			|\delta \cP(t)| \leq \frac{L}{2(\mu+\alpha_0-L/2)} |\delta \Sq(t)| \leq  \frac{L}{2(\mu+\alpha_0-L/2)} e^{-\gamma(\min\{t,t_3\} - t_2 + t_1)} |\delta \Sq_0|.
		\end{align*}
		By induction, the second conclusion of the theorem holds, with $t^* = t_1$.
	\end{proof}
	
	An immediate corollary follows.
	
	\begin{corollary}
		Under the same assumptions as in Theorem \ref{control_smallest_mu_neg}, either the two solutions converge to one another exponentially in time, converge to a bounded error value exponentially in time, or there exists an unbounded sequence $\{t_k\},$ $t_{k+1} > t_k$, such that 
		\begin{align}
			\lep\mu+\alpha_0-\frac{L}{2}\rep|\cP(t_k)| &=  \frac{L}{2}| \Sq(t_k) - \Sq^\dagger(t_k)|. 
		\end{align}
	\end{corollary}
	
	If data is obtained sufficiently regularly, one can construct the following data assimilation algorithm.
	
	\begin{algorithm}[h!]
		\caption{Data Assimilation Method with Smaller $\mu$}
		\label{pseudocode::smallMu}
		\begin{algorithmic}
			\State{\textbf{Input:} $t_0 = 0$, $\cP(0) = 0$, $\Sq(0) = \Sq_0$ }
			\For{$k = 1, \ldots, N$}
			\State{Solve \eqref{manifoldSys_template_PDE} on $[t_{k-1},t_k]$
				\State $\cP(t_k) = 0$, $\Sq(t_k) = \Sq(t_k)$}
			\EndFor
		\end{algorithmic}
	\end{algorithm}
	
	\section{Limiting Case $\mu \to \infty$}
	\indent\indent In this section, we provide an alternate proof to \cite{CarlsonFarhatMartinezVictor_2025_infinite}, which proved that as $\mu \to \infty$ for infinite dimensional dissipative systems (using the test case of the 2D incompressible Navier-Stokes equations) that the $\mu \to \infty$ limit was equivalent to the data assimilation method of direct replacement, i.e. we only consider the equation
	\begin{align}\label{DR_equation_PDE}
		\dot{\Sq_{dr}} = A \Sq_{dr} + G_q(\Sp^\dagger, \Sq_{dr})
	\end{align}
	assuming we fully know $\Sp^\dagger$ and therefore need not relax to it with a nudging term.
	In the following theorem, we have but do not need to make requirements on the dissipativity of the system, and show that for our general system, the $\mu \to \infty$ limit is equivalent to the data assimilation method of direct replacement over a given time window $[0,T]$ for any $0 < T < \infty$.  For legibility, we again presume $L_{pp} = L_{pq} = L_{qp}= L_{qq} = L/\sqrt2$, though the proof can be trivially modified for the more general case.
	
	\begin{theorem}
		Fix $T> 0$.  Suppose Assumption \ref{assumptions_PDmatrix_PDE} and $L_{pp} = L_{pq} = L_{qp}= L_{qq} = L/\sqrt2$; suppose further that $\alpha_q > L/2$.  Consider two solutions to \eqref{rewritten_DA_IMdata} with initial data $\cP(0) = 0, \Sq(0) = \Sq^\dagger, \cP'(0) = 0, \Sq'(0) = q_0$ arbitrary.  In the limit as $\mu \to \infty$, $\cP \to  0$ in $C([0,T];H)$ and $\Sq\to \Sq_{dr}$, where $\Sq_{dr}$ is the solution to \eqref{DR_equation_PDE}, also in $C([0,T];H)$.
	\end{theorem}
	\begin{proof}
		Let $\mu_q > 0$.  Then, for $\gamma > 0$, 
		\begin{align*}
			\frac12 e^{-2\gamma t} &\frac{d}{dt} \lep e^{2\gamma t} \mathcal{V}_{(0,\mu_q(1+1/2t))}(\delta \cP, \Sq)\rep
			\\
			&= 
			\gamma \mathcal{V}_{(0,\mu_q)} + \frac12 \frac{d}{dt}e^{-2\mu_q(t+1/2)}|\delta \Sq|^2 - \mu_qe^{-2\mu_q (t+1/2)}|\delta \Sq|^2 + \frac12 \frac{d}{dt}|\delta \cP|^2
			\\
			&\leq
			-(\alpha_q + \mu_q - \gamma - L/2)e^{-2\mu_q (t+1/2)}|\delta \Sq|^2 - (\mu + \alpha_0 - \gamma-L/2)|\delta \cP|^2
			\\
			&\qquad 
			+ \frac{L}2(1+e^{-2\mu_q(t+1/2)})|\delta \cP||\delta \Sq|
		\end{align*}
		Consequently, we can rewrite this as $z^TQz$ with $z = [\delta \Sq \; \delta \cP]^T$,
		\begin{align*}
			Q = 
			\begin{bmatrix}
				-(\mu_q + \alpha_q - L/2)e^{-2\mu_q (t+1/2)} & \frac{L}4\lep 1+ e^{-2\mu_q (t+1/2)}\rep \\
				* &-(\mu+\alpha_0 - \gamma-L/2)
			\end{bmatrix}.
		\end{align*}
		
		This is only going to remain negative definite if 
		\begin{align*}
			(\mu_q + \alpha_q - L/2)(\mu+\alpha_0 - \gamma-L/2)e^{-2\mu_q (t+1/2)} - \frac{L^2}{16}\lep 1+ e^{-2\mu_q (t+1/2)}\rep^2 
			&> 0
			\\
			(\mu_q + \alpha_q - L/2)(\mu+\alpha_0 - \gamma-L/2) - \frac{L^2}{16}\lep e^{\mu_q (t+1/2)} + e^{-\mu_q (t+1/2)}\rep^2 
			&> 0
			\\
			\mu + \alpha_0- \gamma - L/2 > \frac{L^2}{16(\mu_q + \alpha_q - L/2)} \lep e^{\mu_q (t+1/2)} + e^{-\mu_q (t+1/2)}\rep&^2.
		\end{align*}
		The right hand side is maximized on the interval $[0,T]$ at time $T$, and consequently, choose $\mu = \mu(\mu_q) = \frac{L^2}{16(\mu_q + \alpha_q - L/2)} \lep e^{\mu_q (T+1/2)} + e^{-\mu_q (T+1/2)}\rep^2 +  \epsilon$ for some $\epsilon > 0$.  Thus, for any chosen $\mu(\mu_q)$ and fixed $\mu_q$, for any $t \in [0,T]$,
		\begin{align*}
			\frac{d}{dt}\lep  e^{2\gamma t}\lep  |\delta \cP|^2  + e^{-2\mu_q (t+1/2)} |\delta \Sq|^2 \rep\rep &< 0
			\\
			e^{2\gamma t}\lep  |\delta \cP(t)|^2  + e^{-2\mu_q (t+1/2)} |\delta \Sq(t)|^2\rep &< |\delta \cP_0|^2  + e^{-2\mu_q (t+1/2)} |\delta \Sq(0)|^2
			\\
			&=  e^{-2\mu_q (t+1/2)} |\delta \Sq(0)|^2
			\\
			|\delta \cP(t)|^2  + e^{-2\mu_q (t+1/2)} |\delta \Sq(t)|^2 &< e^{-2( \mu_q(t+1/2)-\gamma t} |\delta \Sq(0)|^2
			\\
			\\
			|\delta \cP(t)|^2   &< e^{-2( \mu_q(t+1/2) -\gamma t} |\delta \Sq(0)|^2
		\end{align*}
		Sending $\mu_q \to \infty$ sends $\mu \to \infty$, and therefore, on the interval $[0,T]$, we have guaranteed that the solutions $\delta \cP \to 0$ in $L^\infty([0,T];H)$ as $\mu \to \infty$. 
		If $|\delta \cP_{dr}(t)| = 0$ for all $t \in [0,T]$, then indeed, for initial condition $\Sq_{dr}(0) = \Sq(0)$, defining $\delta \Sq_{dr} = \Sq_{dr} - \Sq^\dagger$,
		\begin{align*}
			\frac{d}{dt} \delta \Sq_{dr} &= A\delta \Sq_{dr} + G_q(\Sp^\dagger, \Sq_{dr}) - G_q(\Sp^\dagger, 
			\Sq^\dagger) 
			\\
			\frac12 \frac{d}{dt} |\delta \Sq_{dr}|^2 &\leq -\alpha_q|\delta \Sq_{dr}|^2 + \frac{L}{\sqrt2}|\delta \Sq_{dr}|^2,
		\end{align*}
		which decays exponentially to $0$ per our assumptions. 
		Consequently, recall that for $\delta \cP(\mu)$,
		\begin{align*}
			\frac{d}{dt} \delta \Sq &= A\delta \Sq + G_q(\cP+\Sp^\dagger, \Sq) - G_q(\Sp^\dagger, 
			\Sq^\dagger).
		\end{align*}
		Let $D\Sq:= \delta \Sq- \delta \Sq_{dr} = \Sq - \Sq_{dr}$, then
		\begin{align*}
			\frac{d}{dt} D \Sq &= AD \Sq + G_q(\cP+\Sp^\dagger, \Sq) - G_q(\Sp^\dagger, 
			\Sq^\dagger) - G_q(\Sp^\dagger, \Sq_{dr}) + G_q(\Sp^\dagger, 
			\Sq^\dagger) 
			\\
			&= AD \Sq + G_q(\cP+\Sp^\dagger, \Sq) - G_q(\Sp^\dagger, \Sq_{dr}).
		\end{align*}
		Therefore,
		\begin{align*}
			\frac{d}{dt}|D\Sq| \leq -(\alpha_q - L/2)|D \Sq| + \frac{L}2|\delta\cP|,
		\end{align*}
		which implies
		\begin{align*}
			\frac{d}{dt} \lep e^{(\alpha_q-L/2)t}|D \Sq|\rep \leq \frac{L}2|\delta \cP|e^{(\alpha_q-L/2)t}.
		\end{align*}
		Integrating from $0$ to $t \in [0,T]$ yields
		\begin{align*}
			e^{(\alpha_q-L/2)t} |D\Sq(t)| &\leq \frac{L}{2}\|\delta \cP\|_{L^\infty([0,T];H)} \int_0^t e^{(\alpha_q-L/2)s}  ds \\
			e^{(\alpha_q-L/2)t} |D\Sq(t)| &\leq \frac{L}{2(\alpha_q-L/2)}\|\delta \cP\|_{L^\infty([0,T];H)} (e^{(\alpha_q-L/2)t} - 1)
			\\
			|D \Sq(t)| &\leq \frac{L}{2(\alpha_q-L/2)}\|\delta \cP\|_{L^\infty([0,T];H)}
		\end{align*}
		and therefore it is also the case that $\Sq\to \Sq_{dr}$ in $L^\infty([0,T]; H)$ as $\mu \to \infty$.  Consequently, by the fact that these solutions are assumed to be continuous, these convergences hold in $C([0,T];H)$.
	\end{proof}
	
	\appendix
	\section{Proof of Theorem \ref{thm:mu_suff_large_all}}\label{proofPDE_minMu}
	
	\begin{proof}
		Let $\langle\cdot,\cdot \rangle$, $|\cdot|$ be shorthand for the $H$ inner product and norm, respectively.  Let $\cP(0) = 0, \Sq(0) = \Sq^\dagger(0)$, $\cP'(0) = \cP_0$, $\Sq'(0) = \Sq_0$, and let $\gamma > 0$.  Then, using Lemma \ref{lem:orth},
		\begin{align*}
			\frac12 &e^{-2\gamma t}\frac{d}{dt}\lep e^{2\gamma t} \mathcal{V}_{(0,0)}(\delta \cP,\delta \Sq)\rep
			\\
			&= \gamma \mathcal{V}_{(0,0)} + \frac12\frac{d}{dt}(|\delta \Sq|^2 + |\delta \cP|^2)
			\\
			&\leq
			\gamma  \mathcal{V}_{(0,0)} - \alpha_q|\delta \Sq|^2 - (\mu + \alpha_0)|\delta \cP|^2
			\\
			&\qquad 
			+ \langle G_p(\cP'+\Sp^\dagger,\Sq') \rangle - G_p(\cP+\Sp^\dagger,\Sq),\delta \cP \rangle
			\\
			&\qquad + \langle G_q(\cP'+\Sp^\dagger,\Sq') \rangle - G_q(\cP+\Sp^\dagger,\Sq),\delta \Sq \rangle
			\\
			&\leq
			\gamma  \mathcal{V}_{(0,0)} - \alpha_q|\delta \Sq|^2 - (\mu + \alpha_0)|\delta \cP|^2
			\\
			&\qquad 
			+ \sqrt{L_{pp}^2|\delta \cP|^2+L_{pq}^2|\delta \Sq|^2}|\delta \cP| + \sqrt{L_{qp}^2|\delta \cP|^2+L_{qq}^2|\delta \Sq|^2}|\delta \Sq|
			\\
			&\leq 
			\gamma  \mathcal{V}_{(0,0)} - \alpha_q|\delta \Sq|^2 - (\mu + \alpha_0)|\delta \cP|^2
			\\
			&\qquad 
			+ \frac{1}{\sqrt2}(L_{pp}|\delta \cP|+L_{pq}|\delta \Sq|)|\delta \cP| + \frac{1}{\sqrt2}(L_{qp}|\delta \cP|+L_{qq}|\delta \Sq|)|\delta \Sq|
			\\
			&=
			-\lep\alpha_0+\mu - \gamma -\frac{L_{pp}}{\sqrt2}\rep|\delta \cP|^2 + \frac{L_{pq}+L_{qp}}{\sqrt2}|\delta \cP||\delta \Sq| - \lep\alpha_q - \gamma - \frac{L_{qq}}{\sqrt2}\rep|\delta \Sq|^2
		\end{align*}
		The quadratic form can therefore be written
		\begin{align*}
			\begin{bmatrix}
				|\delta q| & |\delta P|
			\end{bmatrix}
			\; Q\;
			\begin{bmatrix}
				|\delta q| \\ |\delta P|
			\end{bmatrix}
			\quad 
			Q :=
			\begin{bmatrix}
				-\lep\alpha_q - \gamma - \frac{L_{qq}}{\sqrt2}\rep & \frac{L_{pq}+L_{qp}}{2\sqrt2}
				\\
				* & - \lep\mu + \alpha_0 - \gamma - \frac{L_{pp}}{\sqrt2}\rep.
			\end{bmatrix}.
		\end{align*}
		Again, by our assumptions on $\alpha_q$, $Q(1,1) <0$.  To employ Sylvester's criterion, we need to show
		\begin{align}
			\lep\alpha_q - \gamma - \frac{L_{qq}}{\sqrt2}\rep\lep\mu + \alpha_0 - \gamma - \frac{L_{pp}}{\sqrt2}\rep &> \frac{(L_{pq}+L_{qp})^2}{8},
			\label{detQcondition_muSuffLarge}
		\end{align}
		but this is true by assumption.
	\end{proof}
	
	\textbf{Acknowledgments:}  E.C. would like to thank Professor Andrew Stuart for many stimulating discussions, support, and guidance on this paper.  E.C. was supported in part by the Department of Defense Vannevar Bush Faculty Fellowship, under ONR award N00014-22-1-2790.

	\textbf{Disclosure of AI Use:} No AI was used in the preparation of this manuscript.  The authors assume responsibility for all content.
	
	\printbibliography

@article{Azouani_Olson_Titi_2014,
	title        = {Continuous data assimilation using general interpolant observables},
	author       = {Azouani, A. and Olson, E. and Titi, E. S.},
	year         = 2014,
	journal      = {J. Nonlinear Sci.},
	volume       = 24,
	number       = 2,
	pages        = {277--304},
	doi          = {10.1007/s00332-013-9189-y},
	issn         = {0938-8974},
	url          = {http://dx.doi.org/10.1007/s00332-013-9189-y},
	fjournal     = {Journal of Nonlinear Science},
	mrclass      = {76D05 (35Q30 37C50)},
	mrnumber     = 3183055
}

@article{Balakrishna_Carlson_Jayanti_2025,
author = {Balakrishna, Abhishek and Carlson, Elizabeth and Jayanti, Pranava ~Chaitanya},
title = {Data assimilation and local-in-time global control of inviscid systems using partially resolved measurements},
journal = {Phys. D},
volume = {483}, 
year = {2025}, 
pages = {134929},
doi = {10.1016/j.physd.2025.134929},
url = {https://doi.org/10.1016/j.physd.2025.134929}
}

@article{Biswas_Branicki_2024,
      title={A unified framework for the analysis of accuracy and stability of a class of approximate {G}aussian filters for the {N}avier-{S}tokes {E}quations}, 
      author={Biswas, A. and Branicki, M.},
      year={2024},
      journal = {Nonlinearity}, 
      volume  = {37}, 
      number = {125013},
      doi =  {10.1088/1361-6544/ad805b}
}

@article{Bl_mker_2013,
	doi = {10.1088/0951-7715/26/8/2193},
	url = {https://doi.org/10.1088%2F0951-7715%2F26%2F8%2F2193},
	year = 2013,
	month = {jul},
	publisher = {{IOP} Publishing},
	volume = {26},
	number = {8},
	pages = {2193--2219},
	author = {D Blömker and K Law and A M Stuart and K C Zygalakis},
	title = {Accuracy and stability of the continuous-time 3DVAR filter for the Navier{\textendash}Stokes equation},
	journal = {Nonlinearity}
}

@article{CarlsonFarhatMartinezVictor_2025_part1,
    title = {Determining Modes, State Reconstruction, and Intertwinement: A Synchronization Framework},
    author = {Carlson, Elizabeth and Farhat, Aseel, and Martinez, Vincent ~R. and Victor, Collin},
    year = {2025},
    journal={arXiv preprint arXiv:2408.01064},
    url = {https://arxiv.org/abs/2408.01064}
}

@article{CarlsonFarhatMartinezVictor_2025_part2,
    title = {Determining Modes, State Reconstruction, and Intertwinement: Existence of Self-Synchronizing Intertwinements},
    author = {Carlson, Elizabeth and Farhat, Aseel, and Martinez, Vincent ~R. and Victor, Collin},
    year = {2025},
    journal={arXiv preprint arXiv:2512.06720},
    url = {https://arxiv.org/abs/2512.06720}
}

@article{CarlsonFarhatMartinezVictor_2025_infinite,
    title = {On the Infinite-Nudging Limit of the Nudging Filter for Continuous Data Assimilation},
    author = {Carlson, Elizabeth and Farhat, Aseel, and Martinez, Vincent ~R. and Victor, Collin},
    year = {2025},
    journal={arXiv preprint arXiv:2408.02646 (to appear in SICON)},
    url = {https://arxiv.org/abs/2408.02646}
}

@article{Carvalho_etal_2025,
author = {Alexandre N. Carvalho and Phillipo Lappicy and Estefani M. Moreira and Alexandre N. Oliveira-Sousa},
title = {A unified theory for inertial manifolds, saddle point property and exponential dichotomy},
journal = {Journal of Differential Equations},
volume = {416},
pages = {1462-1495},
year = {2025},
issn = {0022-0396},
doi = {https://doi.org/10.1016/j.jde.2024.10.029},
url = {https://www.sciencedirect.com/science/article/pii/S0022039624006855}
}

@article{FoiasProdi1967,
	title        = {Sur le comportement global des solutions non-stationnaires des {\'e}quations de {N}avier-{S}tokes en dimension {$2$}},
	author       = {Foia{\c{s}}, C. and Prodi, G.},
	year         = 1967,
	journal      = {Rend. Sem. Mat. Univ. Padova},
	volume       = 39,
	pages        = {1--34},
	issn         = {0041-8994},
	fjournal     = {Rendiconti del Seminario Matematico della Universit{\`a} di Padova. The Mathematical Journal of the University of Padova},
	mrclass      = {35.16},
	mrnumber     = {},
	mrreviewer   = {D. R. Smith}
}

@book{Foias_Manley_Rosa_Temam_2001,
	title        = {Navier--{S}tokes {E}quations and {T}urbulence},
	author       = {Foias, C. and Manley, O. and Rosa, R. and Temam, R.},
	year         = 2001,
	publisher    = {Cambridge University Press},
	address      = {Cambridge},
	series       = {Encyclopedia of Mathematics and its Applications},
	volume       = 83,
	pages        = {xiv+347},
	isbn         = {0-521-36032-3},
	mrclass      = {76-02 (35Q30 37L30 37N10 76D05 76D06 76F05 76F20)},
	mrnumber     = {1855030 (2003a:76001)},
	mrreviewer   = {Xiaoming Wang}
}

@article{HokeAnthes1976,
	title        = {The initialization of numerical models by a dynamic-initialization technique},
	author       = {Hoke, J. E. and Anthes, R. A.},
	year         = 1976,
	journal      = {Monthly Weather Review},
	volume       = 104,
	number       = 12,
	pages        = {1551--1556}
}

@article{Kalman_Bucy_1961,
	title        = {{New {R}esults in {L}inear {F}iltering and {P}rediction {T}heory}},
	author       = {Kalman, R. E. and Bucy, R. S.},
	year         = 1961,
	month        = {03},
	journal      = {Journal of Basic Engineering},
	volume       = 83,
	number       = 1,
	pages        = {95--108},
	doi          = {10.1115/1.3658902},
	issn         = {0021-9223},
	url          = {https://doi.org/10.1115/1.3658902},
	eprint       ={https://asmedigitalcollection.asme.org/fluidsengineering/article-pdf/83/1/95/5503549/95\_1.pdf}
}

@book{KalnayBook,
	title        = {Atmospheric modeling, data assimilation and predicatability},
	author       = {Kalnay, E.},
	year         = 2003,
	publisher    = {Cambridge University Press}
}

@article{SanzAlonso_Waniorek_2025,
    title = {Long-Time Accuracy of Ensemble Kalman Filters for Chaotic Dynamical Systems and Machine-Learned Dynamical Systems},
    author = {Sanz-Alonso, Daniel and Waniorek, Nathan}, 
    journal = {SIAM J. Appl. Dyn. Syst.},
    volume = {24}, 
    number = {3},
    year = {2025},
    doi = {10.1137/24M1719232}
}

@book{Temam_infDim_1997,
    author = {Temam, Roger},
    year = {1997},
    title = {Infinite-Dimensional Dynamical Systems in Mechanics and Physics},
    proceedings = {Applied Mathematical Sciences}, 
    edition = {2},
    volume = {68}, 
    publisher = {Springer-Verlag, New York}
}

@article{Miklavcic_1991,
    author = {Miklavčič, Milan},
    title = {A sharp condition for existence of an inertial manifold},
    year = {1991},
    journal = {J Dyn Diff Equat},
    volume = {3},
    pages = {437–456},
    url = {https://doi.org/10.1007/BF01049741},
    doi = {10.1007/BF01049741}
}

@article{Romanov_1994,
    author = {Romanov, A. ~V.},
    title = {Sharp Estimates of the Dimension of Inertial Manifolds for Nonlinear Parabolic Equations},
    year =  {1994},
    journal = {Izv. Math.},
    volume = {43},
    number = {1},
    pages = {31},
    doi = {10.1070/IM1994v043n01ABEH001557}
}

@article{Victor_Titi_2025,
title = {On the inadequacy of nudging data assimilation algorithms for non-dissipative systems},
journal = {Discrete and Continuous Dynamical Systems - S},
year = {2025},
issn = {1937-1632},
doi = {10.3934/dcdss.2025151},
url = {https://www.aimsciences.org/article/id/68f89b7967b6ba23df19714e},
author = {Edriss S. Titi and Collin Victor}
}

@article{Zelik_2014,
    author = {Zelik, Sergey},
    title = {Inertial manifolds and finite-dimensional reduction for dissipative PDEs},
    journal = {Proceedings of the Royal Society of Edinburgh: Section A Mathematics},
    year = 2014,
    volume = {144},
    number = {6},
    pages = {1245--1327}, 
    doi = {10.1017/S0308210513000073}
}
	
\end{document}